\documentclass[10pt,reqno]{amsart}

\usepackage[utf8]{inputenc}    
\usepackage[T1]{fontenc}       
\usepackage{lmodern}           

\usepackage{amsmath, amssymb, amsfonts} 
\usepackage{amsthm}            

\usepackage{tikz}
\usetikzlibrary{decorations.pathreplacing}
\usetikzlibrary{arrows.meta}

\usepackage{geometry}          
\usepackage{xcolor}           
\usepackage{hyperref}         
\hypersetup{
	colorlinks  = true,   
	linkcolor   = blue,   
	citecolor   = teal,   
	urlcolor    = cyan    
}

\usepackage{stmaryrd}
\usepackage{amsmath,amsfonts,amssymb,mathrsfs,amsthm}
\usepackage{xcolor}
\usepackage{dsfont}
\usepackage{graphicx}
\usepackage[mathscr]{eucal}
\usepackage{verbatim}
\usepackage{graphics,graphicx}
\usepackage{tikz}
\usetikzlibrary{patterns}
\usepackage{textcomp}
\usepackage{float}
\usepackage{mathtools}
\mathtoolsset{showonlyrefs}
  \usepackage{frcursive}

\newcommand\bna{\begin{eqnarray*}} 
	\newcommand\ena{\end{eqnarray*}}

\newcommand\bnan{\begin{eqnarray}} 
	\newcommand\enan{\end{eqnarray}}

\newcommand\bnp{\begin{proof}} 
	\newcommand\enp{\end{proof}}

\newcommand\bneq{\begin{eqnarray*}\left\lbrace \begin{array}{rcl}}
		\newcommand\eneq{\end{array} \right.\end{eqnarray*}}
\newcommand\bneqn{\begin{eqnarray}\left\lbrace \begin{array}{rcl}}
		\newcommand\eneqn{\end{array} \right.\end{eqnarray}}

\newcommand\nor[2]{\left\|#1\right\|_{#2}}
\newcommand\sgn{\textnormal{sgn}}

\newcommand\x{\mathcal{X}}

\DeclareMathOperator{\Invisible}{\text{\cursive{I}}}

\newcommand\n{\vec{n}}

\newcommand{\ban}{\mathcal{B}}

\newcommand{\pot}{\mathsf{q}}

\newcommand{\uw}{u^W}
\newcommand{\suw}{\mathsf{u}^W}

\newcommand{\tb}{\tilde{B}}

\def\x{{\bf x}}
\def\q{{\mathsf q}}

\newcommand{\tu}{\tilde u}
\DeclareMathOperator{\mes}{Leb}

\numberwithin{equation}{section}

\newtheorem{lemma}{Lemma}[section]
\newtheorem{theorem}[lemma]{Theorem}
\newtheorem{proposition}[lemma]{Proposition}
\newtheorem{corollary}[lemma]{Corollary}
\newtheorem{assumption}[lemma]{Assumption}

\theoremstyle{definition}

\newtheorem{definition}[lemma]{Definition}
\newtheorem{remark}[lemma]{Remark}

\newcommand{\G}{\ensuremath{\mathcal G}}

\renewcommand{\P}{\ensuremath{\mathcal P}}

\newcommand{\ID}{\ensuremath{\mathbb D}}

\newcommand{\X}{\ensuremath{\mathcal X}}
\newcommand{\Y}{\ensuremath{\mathcal Y}}

\DeclareMathOperator{\Int}{Int}

\newcommand{\mb}[1]{\ensuremath{\mathbb{#1}}}
\newcommand{\N}{{\mb{N}}}
\newcommand{\Q}{{\mb{Q}}}
\newcommand{\R}{{\mb{R}}}
\newcommand{\C}{{\mb{C}}}

\newcommand{\y}{\ensuremath{y}}

\newcommand{\eps}{\varepsilon}

\newcommand{\T}{\ensuremath{\mathbb T}}

\newcommand{\J}{\ensuremath{I}}

\renewcommand{\S}{\ensuremath{\mathbb S}}

\DeclareMathOperator{\supp}{supp}

\DeclareMathOperator{\dist}{dist}

\renewcommand{\d}{\ensuremath{\partial}}

\def\x{x}

\newcommand{\Z}{\mathbb Z}

\newcommand{\bfr}{\mathbf{B}_R} 
\newcommand{\bff}{\mathbf{B}}
\newcommand{\bj}{\mathbf{B}^j} 
\newcommand{\bi}{\mathbf{B}^i}

\begin{document}
	
	\title[Invisible solutions II]{Invisible solutions for Schrödinger and wave equations II. Geometric control}
	\author{Spyridon Filippas}
	\address{Department of Mathematics and Statistics, University of Jyväskylä, Jyväskylä, 40014, Finland}
	\email{spyridon.s.filippas@jyu.fi}
	
	\author{Camille Laurent}
	\address{CNRS UMR 9008, Universit\'e Reims-Champagne-Ardennes, Laboratoire de Math\'ematiques de Reims (LMR), Moulin de la Housse-BP 1039, 51687 REIMS cedex 2, France.}
	\email{camille.laurent@univ-reims.fr}
	
	\author{Matthieu L\'eautaud}
	\address{Laboratoire de Math\'ematiques d'Orsay, UMR 8628, Universit\'e Paris-Saclay, CNRS, B\^atiment 307, 91405 Orsay Cedex France, and Institut Universitaire de France, Paris, France.}
	\email{matthieu.leautaud@universite-paris-saclay.fr}
	
	\date{\today}
	
	\begin{abstract}
    		We construct nontrivial solutions to the wave and Schr\"odinger equations, in bounded planar domains, which vanish for all times on a subdomain $\omega$ satisfying the Geometric Control Condition (GCC) of Bardos-Lebeau-Rauch-Taylor~\cite{BLR:92}.
        The equations have a potential with critical Gevrey regularity in time.
        The proof relies on $(i)$ similar solutions on the disk, constructed in the companion paper~\cite{FLL:26}, $(ii)$ a procedure to glue such solutions to a constant function, $(iii)$ a procedure for patching many such solutions altogether, $(iv)$ a geometric construction to prove that the union of sufficiently many well-chosen disjoint disks in a domain with {\em non-trapping boundary} satisfies GCC.
        This yields several geometric situations in which $\omega$ satisfies GCC but the set of invisible solutions from $\omega$ is not reduced to the trivial one, answering in particular an open question of Dehman-G\'erard-Lebeau~\cite{DGL:06}.
      	\end{abstract}
	
	\maketitle

	\section{Introduction}

    \subsection{Background}
Invisible solutions were introduced by Bardos, Lebeau and Rauch in the seminal articles~\cite{BLR:88,BLR:92} in the context of observation and control theory for the wave equation. Given $\Omega \subset \R^d$ a smooth bounded domain, $T>0$ a time horizon, $\pot \in L^\infty((0,T)\times \Omega)$ a potential and an open observation region $\omega \subset \Omega$, one is interested in solutions $u$ to the wave equation
\begin{equation}
\label{e:waves-0TOmega}
\left\{ 
\begin{array}{rl}
(\d_t^2-\Delta + \pot) u =0 , & \text{ in }(0,T) \times \Omega , \\
u = 0, & \text{ on }(0,T) \times \d \Omega ,
\end{array}
\right.
\end{equation}
where $\Delta$ denotes the usual Euclidean Laplace operator on $\R^d$.
The general question is whether (and how precisely) the knowledge of the solution observed only from $(0,T)\times \omega$, namely $u|_{(0,T)\times \omega}$, determines the whole solution $u$.
The set of invisible solutions~\cite{BLR:88,BLR:92}
is defined by \begin{equation}
\label{e:invisiblewave}
 \Invisible := \left\{ u \in H^1((0,T)\times \Omega) , u\text{ solution of~\eqref{e:waves-0TOmega}}, u|_{(0,T)\times \omega} =0 \right\} .   
\end{equation}

A function in the set $\Invisible$ cannot be distinguished from the trivial solution, and a general question in observation/control theory is to understand whether $\Invisible$ is reduced to $\{0\}$ or not.
In the articles~\cite{BLR:88,BLR:92}, focus is put on observability:
\begin{equation}
\label{e:obs}
\text{there is } C>0 \text{ such that for all solution }u\text{ of~\eqref{e:waves-0TOmega},} \quad  \|u\|_{H^1((0,T)\times \Omega)} \leq C \|u\|_{H^1((0,T)\times \omega)} .
\end{equation}
Of course,~\eqref{e:obs} implies in particular $\Invisible =\{0\}$. Motivated by this observability question, Bardos, Lebeau and Rauch introduced the following definition.
\begin{definition}[Geometric Control Condition]
\label{d:GCC}
We say that the set $(0,T)\times\omega$
satisfies the Geometric Control Condition (GCC) if all rays of geometric optics in $(0,T)\times \Omega$ intersects $(0,T)\times\omega$.
\end{definition}
In this definition, ray of geometric optics means projection onto $(0,T)\times \overline{\Omega}$ of a Melrose-Sj\"ostrand generalized bicharacteristic curve~\cite{MS:78}. The latter is uniquely defined under the assumption that $\d \Omega$ has finite order contact with its tangents.

In~\cite[Corollaries~3.6 and~3.7]{BLR:92}, the authors show that if $\pot \in C^\infty((0,T)\times \overline{\Omega})$ 
and if $(0,T)\times\omega$
satisfies GCC, then $(i)$ $\Invisible \subset C^\infty((0,T)\times \overline{\Omega})$ and $(ii)$ $\Invisible$ is a {\em finite dimensional} vector subspace.

Then, in~\cite[Theorem~3.8]{BLR:92}, they prove that if in addition $\pot(t,x)=\pot(x)$ is time-independent, then  $\Invisible=\{0\}$. 

\medskip
Beyond GCC and time-independent operators, the understanding of the set $\Invisible$ is also identified as an important difficulty linked to the general method~\cite[Page~1029, paragraphs~2 and~3 of the section ``Disadvantages'']{BLR:92}\footnote{Note that the last disadvantage, namely paragraph~1 of the section ``Disadvantages'', is concerned with regularity of the coefficients.}:

{\em
``2. For problems with time-dependent coefficients, our general result shows that
the achievable state is at most of finite codimension being the annihilator of the
(finite-dimensional) family of invisible solutions. For such time-dependent problems,
we must then examine as a separate question whether these states exist.

3. Another disadvantage is in the nature of the analysis. The use of geometric
optics controls high-frequency effects. A finite-dimensional family of smooth solutions
is outside the scope of such ideas. It is somewhat surprising that for time-independent
equations, a short compactness argument together with unique continuation properties
of the generator suffice to show that the finite space of invisible solutions is empty.''
}

Robbiano proved in~\cite{Robbiano:91} that GCC was not necessary if $\pot(t,x)=\pot(x)$ is time-independent: for any $\omega\neq \emptyset$ and $T$ large enough one has $\Invisible=\{0\}$ (related unique continuation statements from $\R_t \times \omega$ were already known~\cite{RT:72,Lerner:88}). In a subsequent work, the minimal time required was improved by H\"ormander in~\cite{Hormander:92}, and Tataru~\cite{Tataru:95} 
finally proved that $\Invisible=\{0\}$ for all $\pot \in \G^1((0,T);L^\infty(\Omega))$ and any $\omega\neq \emptyset$ as soon as $T>T_0(\Omega,\omega)$, where $T_0(\Omega,\omega)$ is an explicit optimal time.
This eventually led to the general Robbiano-Zuily-H\"ormander-Tataru theorem~\cite{RZ:98,Hor:97,Tataru:99}, see also~\cite{LL:15} for a quantitative statement and~\cite{LL:23notes} for historical background.

Here, given $\J \subset \R$ an open interval, $(\ban, \| \cdot \|_{\ban})$ a Banach space and $s>0$, we say that $f$ is of class Gevrey $s$, with values in $\ban$, denoted $f \in \mathcal{G}^s(\J;\ban)$ if $f\in C^\infty_b(\J ;\ban)$ is such that there are constants $C,L >0$ such that for all $\alpha \in \N$  
\begin{equation*}
\sup_{t \in \J} \nor{f^{(\alpha)}(t)}{\ban}\leq C L^{\alpha} \alpha!^s .
\end{equation*}
The case $s=1$ in the Tataru-Robbiano-Zuily-H\"ormander theorem corresponds to potentials that are real-analytic in time.

\medskip
Although several local (resp. semiglobal) counterexamples to unique continuation were available in the literature \cite{Hoermander:63,Alinhac:83,AB:79,AB:95,Hormander:00,GS:24} (resp.~\cite{Kumano:63,Takase:21}, see also a review in~\cite[Section~2.4]{LL:23notes} and~\cite[Chapter 6.2]{Lerner:book-carleman}), genuine invisible solutions (that is to say, which satisfy a well-posed Cauchy problem) were constructed only recently. Namely, in the companion article~\cite{FLL:26}, we proved on the open unit disk $\Omega= \Int(\ID)$ existence of $\pot \in \G^{1+\eps}((0,T);C^\ell(\ID))$ 
such that $\Invisible \neq\{0\}$ for the wave equation~\eqref{e:waves-0TOmega}. This proves that $\G^{1}$ in time is the critical regularity for having $\Invisible =\{0\}$. However, the set $\omega$ in~\cite{FLL:26} is any concentric disk in $\ID$, and hence does not satisfy GCC. 
The aim of the present article is to exhibit a large family of situations in which $(0,T)\times \omega$ satisfies GCC in $(0,T)\times \Omega$, $\pot \in \G^{1+\eps}((0,T);C^\ell(\Omega))$ for all $\ell \in \N$ (and in particular is smooth), and such that $\Invisible \neq\{0\}$ for the wave equation~\eqref{e:waves-0TOmega}. This shows that geometric control \textit{does not help to discard invisible solutions}. Even though~\cite[Page~1029, paragraph~3 of  ``Disadvantages'']{BLR:92} suggests that Bardos, Lebeau and Rauch anticipated that such a phenomenon might indeed occur, it was far from clear whether this was actually the case. The heart of the  proof relies on the construction in our previous article~\cite{FLL:26}, itself building on~\cite{Kumano:63,Takase:21}.
 We also refer to the recent related preprints~\cite{LLZ:26-1,LLZ:26-2}, where a similar statement is announced, 
  see Remark~\ref{remark_llm} below.

\medskip
A similar discussion holds for the Schr\"odinger equation
\begin{equation}
\label{e:schro-0TOmega}
\left\{ 
\begin{array}{rl}
(-i\d_t-\Delta + \pot) u =0 , & \text{ in }(0,T) \times \Omega , \\
u = 0, & \text{ on }(0,T) \times \d \Omega .
\end{array}
\right.
\end{equation}
The story however differs slightly due to {\em infinite speed of propagation}.
In this situation, given an observation open set $\omega\subset \Omega$, we may introduce as well the set of invisible solutions from $(0,T)\times \Omega$
\begin{equation}
\label{e:invisibleSchrod}
\Invisible := \left\{ u \in C^0((0,T);L^2 (\Omega)) , u\text{ weak solution of~\eqref{e:schro-0TOmega}}, u|_{(0,T)\times \omega} =0 \right\} .
\end{equation}
A variant of the result of Lebeau~\cite{Leb:92} (who considers $H^1$ regularity, $\pot=0$, and boundary observation) shows that if $\q(t,x)=\q(x)$ does not depend on $t$, and if $(0,\check{T})\times \omega$ satisfies GCC for some $\check{T}>0$, then for all $T>0$
\begin{equation}
\label{e:obs-schro}
\text{there is } C>0 \text{ such that for all solution }u\text{ of~\eqref{e:schro-0TOmega},} \quad  \|u\|_{L^2((0,T)\times \Omega)} \leq C \|u\|_{L^2((0,T)\times \omega)} , 
\end{equation}
and, in particular, $\Invisible=\{0\}$.
It is now understood that GCC is not necessary for the observability inequality~\eqref{e:obs-schro} to hold: it is also satisfied on tori~\cite{Jaffard:90,K:92,AnantharamanMaciaTore,AnantharamanKMacia,BBZ14} for any $\omega \neq \emptyset$, on the disk~\cite{ALM:16} if $\omega$ intersects the boundary, on the equilateral triangle~\cite{AL:26}, or on negatively curved manifolds~\cite{AnRiv,NAQUE,DJ:17,DJN:20}.
Concerning the less demanding question of existence of invisible solutions, Masuda~\cite{masuda} proved that for any $\omega\neq \emptyset$ and $T>0$, $\Invisible=\{0\}$ if $\pot(t,x)=\pot(x)$ is time independent. 
Tataru~\cite{Tataru:95} generalized this result to $\pot \in \G^1((0,T);L^\infty(\Omega))$ for slightly more regular solutions, see also \cite{LL:15} for a quantitative statement. 
We finally proved in~\cite{FLL:XEDP,FLL:25} that 
if $\pot \in \G^2((0,T);L^\infty(\Omega))$, $\omega\neq \emptyset$ and $T>0$, then $\Invisible=\{0\}$. Local (resp. semiglobal) counterexamples with $\pot \in C^\infty$ to unique continuation were proved in~\cite{LZ:82} (resp.~\cite{Takase:21}) for the  Schr\"odinger equation. But no invisible solutions was evidenced before we proved in~\cite{FLL:26}, on the unit disk $\Omega=\Int(\ID)$, existence of $\pot \in \G^{2+\eps}((0,T);C^\ell(\ID))$
such that $\Invisible \neq\{0\}$ for the Schr\"odinger equation~\eqref{e:schro-0TOmega}.
However, as for the case of the wave equation, the set $\omega$ in~\cite{FLL:26} is any concentric disk in $\ID$, and hence does not satisfy GCC. We exhibit in the present article a large family of situations in which $(0,T)\times \omega$ satisfies GCC (a very demanding condition, under which the high frequency part of the equation is controlled) in $(0,T)\times \Omega$, $\pot \in \G^{2+\eps}((0,T);C^\ell(\Omega))$ for all $\ell \in \N$ (and in particular is smooth), and such that $\Invisible \neq\{0\}$ for the Schr\"odinger equation~\eqref{e:schro-0TOmega}. 
This answers a question asked by Dehman, G\'erard and Lebeau in~\cite[Remark~3 bottom of p731]{DGL:06}: {\em``In
particular, especially for Schr\"odinger equation, it would be interesting to know if
the geometric control condition does or does not imply the unique continuation
property.''}

	\subsection{Results}
    \label{subsec_results}
	
	This article is devoted to the construction of nice solutions to the Schr\"odinger and the wave equations, which vanish identically on a large part of a planar domain for all times, violating unique continuation. The equation has a potential with critical (Gevrey) regularity.

   All along the article we use the following notation for balls/disks: with $|\cdot|$ the Euclidean norm in $\R^2$, we write \begin{itemize}
       \item $B(x_0,R):=\{x \in \R^2 , \: |x-x_0|^2 < R^2\}$ for the open ball of center $x_0$ and radius $R>0$,
       \item $\bff(x_0,R):= \overline{B}(x_0,R)=\{x  \in \R^2 , \: |x-x_0|^2 \leq R^2\}$ for the closed ball with center $x_0$ and radius $R>0$,
       \item $\bfr:=\bff(0,R)$ (resp. $B_R:=B(0,R)$) for the closed (resp. open) ball with center $0$ and radius $R>0$,
       \item $\mathbf{B}$ or $\bi$ for a closed ball in $\R^2$, whose center and radius are unspecified.
      \end{itemize}
   
       We also write $\T^2_\Gamma : = \R^2/\Gamma$, where $\Gamma$ is a fixed rank $2$ lattice in $\R^2$, which we always endow here with the flat Euclidean metric. We define similarly closed balls on $\T^2_\Gamma$ with the distance inherited from the flat metric. We call a closed ball regular if we have additionally $R<\operatorname{Inj}(\T^2_\Gamma)$ where $\operatorname{Inj}(\T^2_\Gamma)$ is the injectivity radius. In particular, a regular ball in $\T^2_\Gamma$ is contained in a local coordinate patch where it can be identified with a Euclidean ball, and its boundary is a smooth submanifold of $\T^2_\Gamma$.

	\begin{theorem}[Invisible solutions for the Schrödinger equation]
		\label{t:main-thm-schrodBalls}
		Let $\Omega$ be a smooth bounded domain of $\R^2$ and $(\bi)_{i\in\{1,\dots, N\}}$ be a finite collection of {\em pairwise disjoint closed balls} such that $\bi \subset \Omega$ for all $i\in\{1,\dots, N\}$, and set $\omega := \bigcup_{i=1}^N \Int(\bi)$. 
		Then, for any $\eps >0$ there exist functions 
		$$
		\pot  \in  \bigcap_{\ell \in \N} \mathcal{G}^{2+\eps}(\R_{t};C^\ell(\overline{\Omega};\C)) , \quad \mathsf{u} \in  \bigcap_{\ell \in \N} \mathcal{G}^{2+\eps}(\R_{t};C^\ell(\overline{\Omega};\C)) ,
		$$
		such that 
		\begin{equation}
			\label{e:schrod-pot_patch}
			\left\{
			\begin{array}{rl}
				(-i \d_t - \Delta + \pot)\mathsf{u} = 0 , & \text{ in } \R \times\Omega , \\
				\mathsf{u}  =0 , & \text{ on } \R \times \d \Omega  , \\
			\end{array}
			\right.
		\end{equation}
		satisfying in addition 
		\begin{equation*}
			\begin{array}{l}
                 \supp(\mathsf{u})= \R\times(\Omega \setminus \omega) , \quad \text{ and }\quad 
				\|\mathsf{u} (t,\cdot)\|_{L^2(\Omega)} =1  , \quad \text{ for all }t \in \R .
			\end{array}
		\end{equation*}
		The same result holds if the Dirichlet boundary condition
        $\mathsf{u}|_{\R \times \d \Omega}  =0$ is replaced by the
        Neumann boundary condition $\d_\nu\mathsf{u}|_{\R \times \d \Omega}  =0$, or if $\Omega = \T^2_\Gamma$ and the closed balls are assumed regular. 
	\end{theorem} 
    We also have a similar result for the wave equation, in which the critical Gevrey class is $\G^1$ instead of $\G^2$.
    \begin{theorem}[Invisible solutions for the wave equation]
    		\label{t:main-thm-waveBalls}
		Let $\Omega$ be a smooth bounded domain of $\R^2$ and $(\bi)_{i\in\{1,\dots,N\}}$ be a finite collection of {\em pairwise disjoint closed balls} such that $\bi\subset \Omega$ for all $i\in\{1,\dots,N\}$, and set $\omega := \bigcup_{i=1}^N \Int(\bi)$. 
		Then, for any $\eps >0$ there exist functions 
		$$
		\pot^W  \in  \bigcap_{\ell \in \N} \mathcal{G}^{1+\eps}(\R_{t};C^\ell(\overline{\Omega};\C)) , \quad \mathsf{u}^W \in  \bigcap_{\ell \in \N} \mathcal{G}^{1+\eps}(\R_{t};C^\ell(\overline{\Omega};\C)) 
		$$
		such that 
		\begin{equation}
			\label{e:wave-pot_patch}
			\left\{
			\begin{array}{rl}
				(\d_t^2 - \Delta + \pot^W)\mathsf{u}^W = 0 , & \text{ in } \R \times\Omega , \\
				\mathsf{u}^W  =0 , & \text{ on } \R \times \d \Omega  , \\
			\end{array}
			\right.
		\end{equation}
		satisfying in addition 
		\begin{equation*}
			\begin{array}{l}
                 \supp(\mathsf{u}^W)= \R\times (\Omega \setminus \omega), \quad \text{ and }\quad 
				\|\mathsf{u}^W (t,\cdot)\|_{L^2(\Omega)} =1  , \quad \text{ for all }t \in \R .
			\end{array}
		\end{equation*}
		The same result holds if the Dirichlet boundary condition
        $\mathsf{u}^W|_{\R \times \d \Omega}  =0$ is replaced by the
        Neumann boundary condition $\d_\nu\mathsf{u}^W|_{\R \times \d \Omega}  =0$, or if $\Omega = \T^2_\Gamma$ and the closed balls are assumed regular. 
	\end{theorem}
        These two results are completed with a  geometric construction, showing that in general domains with \emph{non-trapping boundary}, a finite union of sufficiently many well-chosen balls  satisfies GCC.
	\begin{definition}
    \label{d:non-trapping-bdry}
		We say that a smooth domain $\Omega \subset \R^d$ has \emph{non-trapping boundary} if $\d \Omega$ has finite order contact with its tangents and there exist $\epsilon>0$ and a time $T_0>0$ so that for any generalized geodesic $\gamma$, there exists $t\in [0,T_0]$ such that $\dist(\gamma(t),\d\Omega)\geq \epsilon$.
	\end{definition}
In dimension $2$, a Euclidean domain with non-trapping boundary is essentially a domain having a non-convex exterior boundary, see Proposition~\ref{prop_non_trapping} for a precise equivalent statement. 

By generalized geodesic, we mean the projection on $\overline{\Omega}$ of a generalized bicharacteristic curve of the wave operator (as introduced by Melrose-Sj\"ostrand \cite{MS:78}),  used in Definition~\ref{d:GCC}, see Definition~\ref{d:defgeodes}. Note that since we are considering the Euclidean Laplacian, the generalized geodesics consist in straight lines inside $\Omega$, bouncing at the boundary according to the Snell-Descartes' law, when they are not tangential. The main subtlety in the definition comes from  glancing rays. 

\begin{figure}[ht]
\centering
\begin{tikzpicture}[>=stealth]
\filldraw[thick, fill=blue!8] plot[smooth cycle] coordinates {(4.950,0.000) (4.898,0.526) (4.746,1.030) (4.502,1.490) (4.180,1.889) (3.795,2.213) (3.367,2.455) (2.918,2.612) (2.465,2.690) (2.028,2.696) (1.620,2.645) (1.251,2.554) (0.926,2.440) (0.646,2.322) (0.404,2.216) (0.193,2.135) (0.000,2.088) (-0.188,2.079) (-0.384,2.106) (-0.601,2.162) (-0.849,2.236) (-1.134,2.314) (-1.457,2.379) (-1.816,2.414) (-2.201,2.402) (-2.602,2.330) (-3.002,2.188) (-3.384,1.973) (-3.729,1.685) (-4.019,1.330) (-4.239,0.920) (-4.375,0.470) (-4.422,0.000) (-4.375,-0.470) (-4.239,-0.920) (-4.019,-1.330) (-3.729,-1.685) (-3.384,-1.973) (-3.002,-2.188) (-2.602,-2.330) (-2.201,-2.402) (-1.816,-2.414) (-1.457,-2.379) (-1.134,-2.314) (-0.849,-2.236) (-0.601,-2.162) (-0.384,-2.106) (-0.188,-2.079) (-0.000,-2.088) (0.193,-2.135) (0.404,-2.216) (0.646,-2.322) (0.926,-2.440) (1.251,-2.554) (1.620,-2.645) (2.028,-2.696) (2.465,-2.690) (2.918,-2.612) (3.367,-2.455) (3.795,-2.213) (4.180,-1.889) (4.502,-1.490) (4.746,-1.030) (4.898,-0.526)};
\foreach \x/\y/\r in {1.722/0.503/0.600, 0.114/0.827/0.600, 1.914/-1.645/0.600, -3.210/0.863/0.600, -2.166/-0.469/0.600, 3.414/-0.169/0.600, -1.374/0.911/0.600, 0.678/-0.949/0.600, 1.890/1.847/0.600, -1.314/-1.465/0.600, -0.594/-0.349/0.600, 3.378/1.067/0.600, -3.378/-0.757/0.600, 3.258/-1.489/0.600, 2.310/-0.553/0.526, -2.466/-1.597/0.522, -2.310/1.595/0.524, 0.834/1.631/0.442, -0.258/-1.441/0.420, 4.254/0.491/0.413, 4.122/-0.925/0.392, 2.910/1.979/0.389, 0.810/0.071/0.374, -0.606/1.547/0.362, -2.298/0.503/0.345, -3.834/0.107/0.341, 0.978/-1.873/0.323, -1.482/1.847/0.306, 2.658/0.395/0.307, 4.398/-0.241/0.298, 1.422/-0.385/0.298, 2.454/1.103/0.289, 2.646/-2.173/0.267, -1.422/0.011/0.250, -2.922/0.023/0.253, 0.966/0.935/0.223, 0.234/-0.169/0.212, 0.354/-1.729/0.209, 0.150/1.667/0.205, -3.222/-1.573/0.195, 3.534/1.883/0.195, 4.230/1.139/0.196, -3.066/1.679/0.193, 1.530/-0.901/0.194, -0.654/0.479/0.194, -1.362/-0.625/0.181, 1.338/1.211/0.170, -1.890/-2.029/0.163, -1.806/0.239/0.159, 3.918/1.631/0.145, 1.374/-2.209/0.145, -3.954/0.635/0.143, 4.038/-1.489/0.143, -1.002/1.907/0.138, 1.170/2.147/0.138, 2.550/-1.201/0.129, -4.038/-0.361/0.131, 2.238/-2.341/0.132, 2.490/2.339/0.126, 2.586/1.535/0.125, -3.342/0.011/0.125, 2.958/-0.793/0.122, -0.618/1.031/0.119, -1.074/0.227/0.112, -0.066/-0.877/0.111, 3.054/-2.221/0.108, -0.666/-1.837/0.109, 0.846/0.587/0.108, -2.118/0.959/0.105, -1.110/1.607/0.101, -1.854/2.087/0.101, -0.006/0.095/0.101, -2.478/0.947/0.098, 1.206/-1.465/0.095, -0.690/-1.081/0.097, 4.134/1.463/0.093, 1.974/-2.377/0.094, 1.650/-2.329/0.095, -3.390/1.571/0.095, -2.682/-0.985/0.091, 4.554/-0.637/0.089, 4.638/0.107/0.089, 2.334/0.107/0.091, 2.706/-0.037/0.085, 0.114/-0.493/0.087, 1.362/-1.177/0.086, -0.174/1.763/0.085, -0.606/0.791/0.085, -1.974/-1.177/0.085, -3.522/-1.465/0.081, 3.618/-0.865/0.080, 2.046/1.139/0.078, -2.862/1.919/0.080, -2.730/0.335/0.078, 0.330/0.143/0.076, -2.562/0.131/0.076, -0.126/1.511/0.077, -3.918/0.911/0.074, 3.930/-1.717/0.074, -1.314/-0.337/0.075, -1.626/-2.101/0.073, 2.610/-1.789/0.075, -3.054/-1.825/0.073, 0.030/-0.673/0.068, 1.614/1.199/0.069, 2.718/0.803/0.070, 0.558/-1.969/0.067, 3.738/0.455/0.067, -0.390/0.335/0.069, 2.778/-0.973/0.067, 1.782/-0.205/0.069, 2.814/1.487/0.068, 2.394/0.719/0.064, 3.066/0.443/0.062, 1.818/-0.949/0.063, 3.270/-2.185/0.061, 3.378/2.135/0.062, -2.130/-2.125/0.060, 1.026/0.491/0.061, 4.470/0.959/0.062, -1.134/-0.793/0.060, 4.086/0.011/0.060, 0.354/1.895/0.059, 4.050/-0.445/0.058, -0.918/0.359/0.057, 2.286/2.423/0.057, -1.482/-0.337/0.058, 1.266/-0.025/0.057, -4.050/-0.589/0.057, 1.350/2.291/0.057, -1.566/-0.817/0.058, 1.026/-0.349/0.058, 1.698/-0.661/0.057, -3.558/1.463/0.057, -3.030/-1.357/0.055, -2.850/-0.313/0.054, -4.098/0.455/0.052, 3.822/1.847/0.054, 2.526/0.023/0.052, -0.198/0.215/0.052, 2.562/-1.417/0.051, 1.050/0.635/0.049, 2.730/1.355/0.049, 0.642/-1.633/0.050, 0.510/-0.277/0.049, 4.014/1.319/0.049}
  \filldraw[fill=gray!45, draw=gray!70!black, very thin] (\x,\y) circle (\r);
\draw[red, thick, ->] plot[smooth] coordinates {(2.154,2.701) (2.072,2.698) (1.991,2.694) (1.911,2.687) (1.832,2.678) (1.754,2.668) (1.678,2.656) (1.603,2.642) (1.530,2.627) (1.458,2.610) (1.388,2.592) (1.319,2.574) (1.252,2.554) (1.186,2.533) (1.122,2.512) (1.060,2.490) (0.999,2.468) (0.940,2.446) (0.883,2.423) (0.827,2.400) (0.773,2.377) (0.721,2.355) (0.670,2.332) (0.620,2.311) (0.572,2.289)} -- (-0.414,1.852);
\node at (1.722,0.503) {$\mathsf{u}=0$};
\node at (4.00,2.68) {$\Omega$};
\end{tikzpicture}
\caption{The disjoint balls $\bj$, at positive distance from $\d\Omega$, fill $\Omega$ up to a set of arbitrarily small measure; the solution $\mathsf{u}$ vanishes on all of them.  The non-trapping boundary $\d\Omega$ pushes a gliding ray inside $\omega$, the union of the interior of the balls.}
\label{f:packing}
\end{figure}
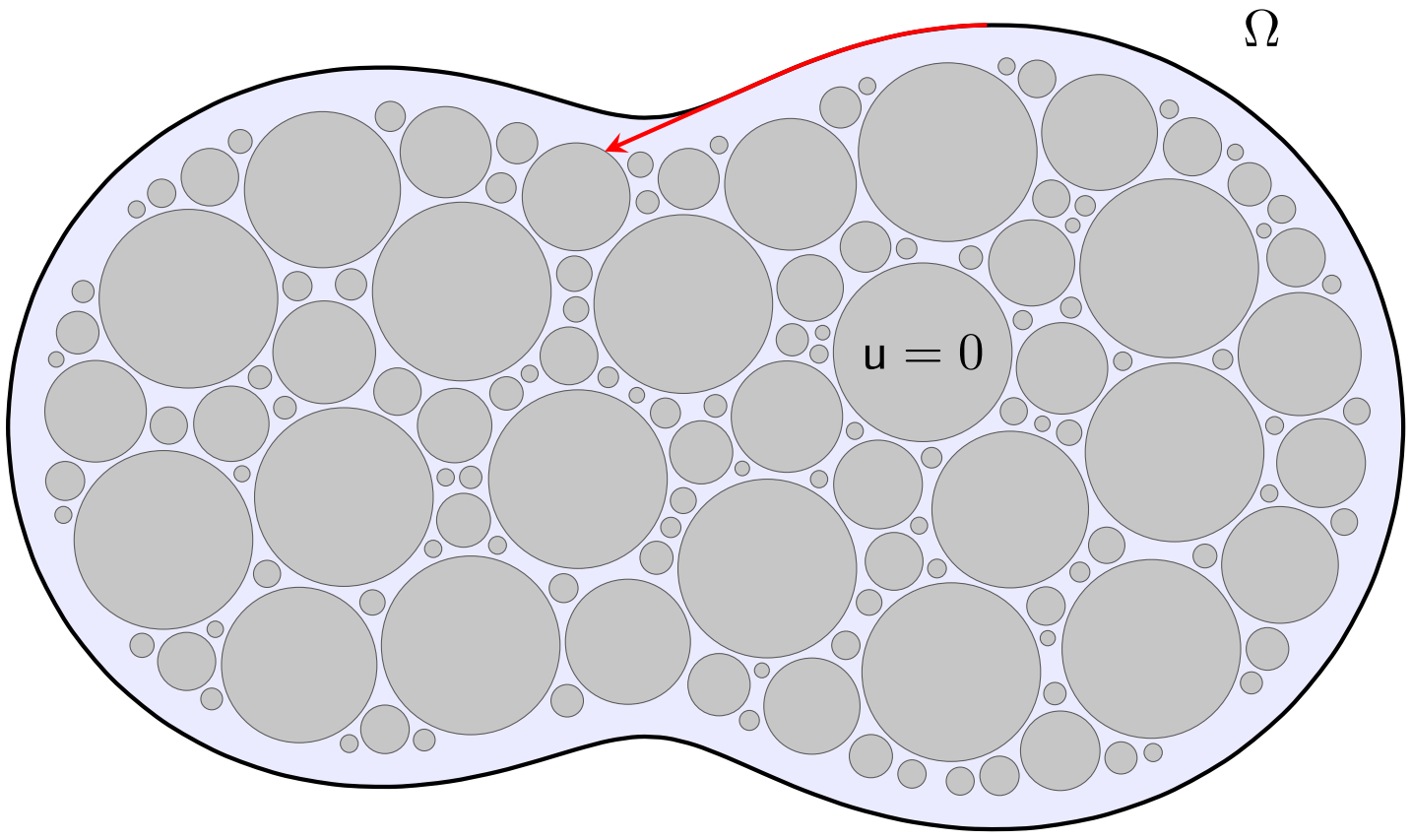

    \begin{theorem}
    \label{t:packing}
    Let $\Omega$ be a smooth bounded domain of $\R^2$ with non-trapping boundary in the sense of Definition~\ref{d:non-trapping-bdry}. Then for any  $\eta>0$, there exists a finite collection of closed balls $(\bj)_{j\in\{1,\dots, N\}}, N\in \N^*$, such that 
    \begin{enumerate}
    \item  $\bj\subset \Omega$ for all $j\in\{1,\dots, N\}$ (the balls do not touch the boundary); 
    \item $i \neq j \implies \bi\cap \bj=\emptyset$ (the balls are pairwise disjoint);
    \item there is $T_0>0$ such that, setting $\omega := \bigcup_{j=1}^N \Int(\bj)$, the set $(0,T_0)\times \omega$ satisfies GCC;
    \item $\mes(\Omega \setminus \omega) \leq \eta$, where $\mes$ denotes the Lebesgue measure on $\R^2$.
    \end{enumerate}
    When $\Omega = \T^2_\Gamma$, the same statement holds with the additional property that the balls are regular.
    Finally, if $\bj=\bff(x_j,\delta_j)$, we can further impose that $\delta_j\in \Q$ for all $j\in\{1,\dots, N\}$.
    \end{theorem}
    Theorem~\ref{t:packing} is illustrated in Figure~\ref{f:packing}. Note that, by adding small balls along rays of geometric optics, we can even make the infimum time for GCC as small as wished.

    Combining Theorem~\ref{t:main-thm-schrodBalls} (resp. Theorem~\ref{t:main-thm-waveBalls}) and Theorem~\ref{t:packing} we see that there are plenty of geometries in which the set $\Invisible$ of invisible solutions is not reduced to $\{0\}$. 
    
	\begin{corollary}[Invisible solutions for the Schrödinger and wave equations under GCC]
		\label{c:main-thm-schrodGCC}
        \label{c:main-thm-waveGCC}
		Let $\Omega$ be a smooth bounded domain of $\R^2$ with non-trapping boundary, and let $\eta>0$ and  $\eps >0$. Then, there exists an open set $\omega\subset \Omega$ such that  
\begin{itemize}
\item $(0,T_0)\times \omega$ satisfies GCC for some time $T_0>0$,
\item $\mes(\Omega\setminus \omega)\leq \eta$,

\end{itemize}		
	    and a potential
		$ \pot  \in  \bigcap_{\ell \in \N} \mathcal{G}^{2+\eps}(\R_{t};C^\ell(\overline{\Omega};\C))$ (resp. $\pot^W  \in  \bigcap_{\ell \in \N} \mathcal{G}^{1+\eps}(\R_{t};C^\ell(\overline{\Omega};\C))$), 
		such that the invisible set $\Invisible$ defined in \eqref{e:invisibleSchrod} for the Schr\"odinger equation~\eqref{e:schro-0TOmega} (resp.~\eqref{e:invisiblewave} for the wave equation~\eqref{e:waves-0TOmega}) satisfies $\Invisible\neq \{0\}$.
		The same result holds for Neumann boundary conditions, or on the torus $\T^2_\Gamma$.
	\end{corollary}


\subsection{Remarks and comments}
In this section, we collect a number of remarks concerning the results presented in the article, their proofs, and the related literature.

\begin{remark}[On the non-trapping boundary assumption]
The assumption of non-trapping boundary in Definition~\ref{d:non-trapping-bdry} is necessary in the statement of Theorem~\ref{t:packing}. 
Indeed, if $\d\Omega$ is trapping (in the sense that it is not non-trapping), then the set $\bigcup_{j=1}^N \Int(\bj)$ cannot satisfy GCC for balls $\bj\subset \Omega$ (not touching the boundary) since there is a generalized geodesic contained in $\d \Omega$.

The assumption $\bj\subset \Omega$ that the balls do not  touch the boundary is necessary in our proofs in order to patch local constructions of Theorem~\ref{t:main-thm-schrod}, that are in essence away from the boundary.

A geometric reformulation of the non-trapping boundary assumption (in terms of the curvature/convexity of the exterior boundary of the set $\Omega$) is provided in Proposition~\ref{prop_non_trapping} in Appendix~\ref{appendix_non_trapping}.
\end{remark}

\begin{remark}[Geometric control versus strong pseudoconvexity]
\label{r:pseudoconvexite}
On the one hand, for wave (resp. Schr\"odinger) operators, with limited-regularity coefficients (typically $L^\infty_{t,x}$ lower-order terms), a sufficient condition for local unique continuation to hold is the so-called {\em strong pseudoconvexity} condition, see e.g.~\cite[Section~2]{LL:23notes} (resp. \cite[Section 1.2.3.]{FLL:26} for a description.

In order to have a local unique continuation statement across a hypersurface $S \subset (0,T)\times \Omega$, this condition (depends a little on the operator at hand but) is a {\em local} condition at a point $(t_0,x_0)\in S$, to be tested for all covectors in $T_{(t_0,x_0)}^*((0,T)\times \Omega)\setminus\{0\}$. In order to obtain a global unique continuation result for a wave (resp. Schr\"odinger) operator with limited-regularity coefficients, one possible approach is to iterate local unique continuation results across a foliation of well chosen hypersurfaces. Even though this involves the global geometry of $\Omega$, the verification of the pseudoconvexity property remains local.
Note that H\"ormander's local unique continuation theorem under strong pseudoconvexity implies e.g. that a solution to the wave (resp. Schr\"odinger) equation (with low regularity coefficients)  vanishing outside of the cylinder $\R_t \times B(0,1)$ has to vanish inside, but does not apply in the converse direction (the present article together with~\cite{FLL:26} show that unique continuation does not hold from the inside of the cylinder to the outside in general).

On the other hand, GCC is a condition on $\Omega,\omega$ (and the Euclidean metric), depending on {\em global} properties of generalized geodesics on $T^*\Omega$ (or equivalently the Melrose-Sj\"ostrand bicharacteristics  on $T^*((0,T)\times\Omega))$). For any $(x_0,\xi_0)\in T^*\Omega\setminus \{0\}$, GCC requires that the ray of geometric optics issued from $(x_0,\xi_0)$ meets $\omega$ at some time $T_0$. The latter time might be large, and the ray could have explored a large part of $\Omega$ before ending up in the set $\omega$, possibly very far from $x_0$. 
This condition is used in high-frequency observability statements through propagation of regularity/singularity (see~\cite{BLR:88,BLR:92}), propagation of compactness (see e.g.~\cite{Leb:96,Burq:97,BG:97}) or the Egorov theorem (see~\cite{LL:16}).

Note that GCC and strong pseudoconvexity are however related. Indeed, strong pseudoconvexity implies a local version of GCC. We refer to~\cite[Section~2.1.2]{LL:23notes} where it is described that close to a strongly pseudoconvex oriented surface $\{\Psi=0\}\ni (t_0,x_0)$, the set $\{\Psi>0\}$ satisfies a local Geometric Control Condition, in the sense that every bicharacteristic curve passing near $(t_0,x_0)$ will meet $\{\Psi>0\}$. 
This is consistent with the fact that Carleman estimates, holding under strong pseudoconvexity, allow to control ``all frequencies at a time'', whereas GCC allows to control high-frequencies, modulo low-frequency remainder terms.

The results of the present paper confirm that one can have GCC, a {\em global condition} on the bicharacteristic flow, even if strong pseudoconvexity, a stronger {\em local condition} on the Hamiltonian vector field, fails at all points of $\d \supp \mathsf{u}^W$ (resp. $\d \supp \mathsf{u}$). Typical such geometric situations are illustrated by Theorem~\ref{t:packing} and Figure~\ref{f:packing}.

\end{remark}
\begin{remark}[Size of the potentials]
\label{rk:size}
In~\cite{FLL:26}, we constructed on the disk $\Omega=\Int(\ID)$ examples of solutions to the wave equation~\eqref{e:wave-pot_patch}, with a small potential $\pot^W$, that is, such that $\nor{\pot^W}{L^{\infty}}$ is as small as desired.
In the setting of Corollary~\ref{c:main-thm-waveGCC}, this is no longer possible. Indeed, if $\omega$ satisfies GCC, the result of Bardos-Lebeau-Rauch~\cite{BLR:92} proves observability for the free wave equation \eqref{e:wave-pot_patch} with $\pot^W=0$. Yet, as observed in \cite[Proposition D.1]{FLL:26} observability is stable by perturbation. As a consequence, observability (and therefore unique continuation) holds for any $\omega$ satisfying GCC and small potential (in the $L^{\infty}$ topology for instance). In particular, the counterexamples in Corollary~\ref{c:main-thm-schrodGCC}
cannot exist with a small potential. 

The same remark applies to the Schr\"odinger equation, for which GCC is also known to be sufficient for the observability of the free equation since the work of Lebeau~\cite{Leb:92}, as already discussed. 

We also refer to Remark~\ref{rk:sizetorus} below, which presents the simplest geometry where a similar situation appears: the Schr\"odinger equation on the square $\Omega=(-2,2)^{2}$ with Neumann boundary condition (or on the torus $\R^2/R\Z^2, R>2$) is observable\footnote{This can be obtained by a symmetrization argument from the same results on the torus $\mathbb{T}^2$ of \cite{Jaffard:90,AnantharamanMaciaTore}.} from $\omega=B(0,1)$. Again according to~\cite[Proposition D.1]{FLL:26}, observability (and in particular unique continuation) still holds in this geometric setting for small $L^\infty$ potentials. Here, we construct a solution of \eqref{e:schrod-pot_patch} that vanishes on $\omega$ for all times. Note that the construction of this example is simpler since it follows directly from the intermediate result of Theorem~\ref{t:main-thm-schrod},  and does not require the geometric construction of Section~\ref{s:mainresults}.\end{remark}
\begin{remark}[Time periodicity]
 The solutions constructed in Theorems~\ref{t:main-thm-schrodBalls} and~\ref{t:main-thm-waveBalls} can be chosen to be periodic in time. 

We refer to Corollary~\ref{cor:period} below, which states that the solutions constructed in Theorem~\ref{t:main-thm-schrodBalls} and~\ref{t:main-thm-waveBalls} have a common period when all the balls $\bi$ have radius $r_i\in \Q$. This is achieved in the geometric construction of Theorem~\ref{t:packing}. Nevertheless, it does not seem that we can easily control the period of the solution for a fixed domain. Of course, with a scaling argument we can obtain a time periodicity fixed in advance up to a scaling of the domain.\end{remark}

\begin{remark}[Preserved quantities]
The solutions constructed in Theorems~\ref{t:main-thm-schrodBalls} and~\ref{t:main-thm-waveBalls} have constant in time $L^2(\Omega)$ norms. They actually have many more conserved quantities, see Lemma~\ref{l:norme_de_u} and Remark~\ref{r:other-norme_de_u}.
\end{remark}
\begin{remark}[Boundary observability]
Strictly speaking, the article~\cite{BLR:92} (unlike~\cite{BLR:88}) is not concerned with the internal observability property, but with the boundary observability problem, namely~\eqref{e:waves-0TOmega} with observation $\d_\nu u|_\Gamma$, where $\Gamma\subset \d\Omega$ is an open subset of the boundary.
In  the setting of Theorems~\ref{t:main-thm-waveBalls} and~\ref{t:packing}, letting $\tilde\Omega := \Omega \setminus\bigcup_{i=1}^N\bi$ and choosing $\Gamma := \bigcup_{i=1}^N\d \bi \subset \d\tilde \Omega$, we obtain that the function $\suw$ satisfies the wave equation in $\tilde \Omega$, with Dirichlet boundary conditions on $\d \tilde{\Omega}$, and in addition that $\d_\nu \suw|_\Gamma=0$ identically.
The last property follows from smoothness of $\suw$ together with vanishing on all $\bi$'s. 
Now we see from Theorem~\ref{t:packing} again that there are plenty of situations in which $\Gamma$ satisfies GCC (note that due to convexity of balls, $\bigcup_{i=1}^N\Int(\bi)$ satisfying GCC is equivalent to $\bigcup_{i=1}^N\d \bi$ satisfying GCC), hence furnishing an analogue of Corollary~\ref{c:main-thm-waveGCC} for invisible solutions from the boundary. The same remark also holds for the Schr\"odinger equation.
\end{remark}
\begin{remark}[Unique continuation for nonlinear equations]
A closely related question concerns the unique continuation property for nonlinear equations of the form 
\begin{equation}\label{e:UCPNL}
  (\d_t^2-\Delta) u=f(u) \text{ in }(0,T)\times \Omega, \quad \partial_t u|_{(0,T)\times \omega}=0 \quad\overset{?}{\Longrightarrow} \quad \partial_t u= 0\ \text{ on } (0,T)\times\Omega .
\end{equation}
In this setting, it is usual to consider $w=\partial_t u$, solution of $(\d_t^2-\Delta) w + \pot w=0$ with potential $\pot=-f'(u)$, and then rely on unique continuation for solutions of linear equations with potential. The counterexamples of Corollary~\ref{c:main-thm-waveGCC} show that this strategy cannot work under the sole assumption that $\omega$ satisfies GCC. Nevertheless, it was proved in \cite{LL:26} (see also the previous works~\cite{JL:13,JL:20} in infinite time) that the unique continuation property \eqref{e:UCPNL} holds under GCC and appropriate assumptions on $u$ and the nonlinearity. Thus, the counterexamples constructed in the present article show that exploiting the structure of the lower order terms as a nonlinearity is actually {\em necessary} to obtain \eqref{e:UCPNL} under the GCC only. 

Unique continuation under GCC was also obtained for the nonlinear Schr\"odinger equation on compact manifolds in~\cite{L:25}. In particular, the question of Dehman, G\'erard and Lebeau in~\cite[Remark~3 bottom of p731]{DGL:06} already mentioned has a {\em negative answer} for general potentials as proved in Corollary~\ref{c:main-thm-schrodGCC}, but a {\em positive answer} for some nonlinear equations.
\end{remark}

\begin{remark}[Comparison with~\cite{LLZ:26-1,LLZ:26-2}]
\label{remark_llm} As already mentioned, invisible solutions for the wave equation under GCC were also announced in~\cite{LLZ:26-1}. The present remark is devoted to a tentative comparison with the present article. Firstly, we emphasize that neither result implies the other. The potential in~\cite{LLZ:26-1} is smooth, real-valued and the construction takes place in a specific planar domain, whereas in the present article, the potentials are complex-valued, with critical Gevrey regularity, in general planar domains with non-trapping boundary. Moreover, our results hold both for Schr\"odinger and wave equations. In particular, Corollary~\ref{c:main-thm-schrodGCC}, which settles the question raised in~\cite{DGL:06} for the Schr\"odinger equation, has no counterpart in~\cite{LLZ:26-1}. 
Finally, we stress the fact that the construction in the present paper is much simpler.

The preprint~\cite{LLZ:26-1} came to our attention as we were submitting~\cite{FLL:26}. We were intrigued by the fact that its local building block is a counterexample of Alinhac–Baouendi type~\cite{AB:79,AB:95} across a hyperplane, a borderline case in which pseudoconvexity only barely fails (see e.g.~\cite[Section 2.4]{LL:23notes} for a discussion on the various counterexamples to unique continuation for waves). It seemed more natural to us to start from a situation where pseudoconvexity, which governs unique continuation, is strongly violated. This is the case for the disk, as in our work~\cite{FLL:26} (which builds on~\cite{Kumano:63,Takase:21}, see the discussion on pseudoconvexity in~\cite[Section 1.2.3]{FLL:26}). To understand the reasons for this surprising choice as well as the strategy of the proof, we studied the document~\cite{LLZ:26-1} with the help of an LLM\footnote{
We refer as well to the AI disclosures in~\cite{LLZ:26-1} and~\cite{LLZ:26-2}.}. This made us realize that these flat local counterexamples are assembled in~\cite{LLZ:26-1} along the edges of regular 64-gons. In particular, this requires  merging of these solutions at the vertices of the 64-gons, an extremely technical procedure. The resulting solution is then joined to a constant. 

From this point forward, we proceeded independently, without any additional use of an LLM, or any use of the arguments in~\cite{LLZ:26-1}. We realized that the solutions constructed in our work~\cite{FLL:26} could indeed be used as (much simpler) building blocks, provided that they can be patched to a constant. We were able to achieve this junction in an elementary fashion (see Theorem~\ref{t:main-thm-schrod}). This allows us to work, from this point forward, with solutions vanishing on balls, which constitute an easy-to-handle building block for the next constructions.

We note finally that a second version of~\cite{LLZ:26-1}, namely~\cite{LLZ:26-2}, which appeared a few days after the first, announces an extension to higher spatial dimensions.
\end{remark}
     \subsection{Sketch of proofs, plan of the article}
     
The proofs of Theorems~\ref{t:main-thm-schrodBalls} and~\ref{t:main-thm-waveBalls} rely on three main ingredients/steps, which we describe now.

The starting point resides in the solutions constructed in our work~\cite{FLL:26}, themselves drawing on those of~\cite{Kumano:63,Takase:21}. These are solutions $u$ to the Schr\"odinger/wave equation with potential $V$ in $\R\times\R^2$, with the appropriate Gevrey regularity, 
vanishing identically on $\R\times\bff_1$, and satisfying in addition $u|_{\d \bff_{R_M}} = 0$, where $R_M>1$ can be chosen as close to $1$ as wished. 

The second ingredient, which is the first step in the proof of the present article, is a procedure to glue this precise solution $u$ to a small constant function outside a slightly larger cylinder $\R \times (\R^2\setminus \bff_{R_M+\delta_M})$, giving rise to a new function $\tu$.
The difficulty is that the patched function $\tu$ should also solve the Schr\"odinger/wave equation with potential. In principle, this is always the case by defining the potential $\pot$ by $\pot=-\frac{P\tu}{\tu}$, with $P$ the operator under consideration. Making sure that $\pot$ does not blow up is the main technical challenge one has to face. 
We perform this step by choosing appropriately the cutoff functions that take advantage of $(i)$ the fact that the solution $u$ produced by the first step satisfies $u|_{\d \bff_{R_M}} = 0$, hence is small near the slightly larger cylinder $\R\times\d \bff_{R_M}$, $(ii)$ the fact that constant functions are solutions to the equation {\em without} potential, $(iii)$ the fact that the solution $u$ furnished by the first step is also a solution to the equation {\em without} potential in a neighborhood of $|x|\geq R_M$. These three properties allow to ensure that $P\tu =0$ in a neighborhood of the set in which $\tu=0$, making the new potential $\pot=-\frac{P\tu}{\tu}$ a smooth function. This part of the program (namely, constructing this function $\tu$) is achieved in Theorems~\ref{t:main-thm-schrod} and~\ref{t:main-thm-wave}.

Once the building block $\tu$ is constructed, the third and last step in the proofs of Theorems~\ref{t:main-thm-schrodBalls} and~\ref{t:main-thm-waveBalls} consists in translating, rescaling several copies of $\tu$, and patching them together. This uses that they are all constant equal to $1$ outside of a ball, hence can be patched into a new smooth function, equal to $1$ outside a finite number of balls. So far the construction concludes the proof of  Theorems~\ref{t:main-thm-schrodBalls} and~\ref{t:main-thm-waveBalls} in the case of Neumann boundary conditions on $\Omega$ or on the torus $\T^2_\Gamma$.
The case of Dirichlet boundary conditions requires an additional step. We glue the function obtained, which is constant near the boundary of $\Omega$, with the eigenfunction $\phi_0$ associated to the first eigenvalue of the Dirichlet Laplace operator in a neighborhood of $\d\Omega$, and prove again that the patched function satisfies the equation with a potential. This eventually concludes the proofs of Theorems~\ref{t:main-thm-schrodBalls} and~\ref{t:main-thm-waveBalls} in the case of Dirichlet boundary conditions.

Note that in addition, we prove that all solutions constructed in Theorems~\ref{t:main-thm-schrodBalls} and~\ref{t:main-thm-waveBalls} (as well as in the intermediate Theorems~\ref{t:main-thm-schrod} and~\ref{t:main-thm-wave}), including those in~\cite{FLL:26}, can be made time periodic. This relies on the periodicity of the building blocks in~\cite{FLL:26} together with a particular choice of the oscillation scales (well-chosen integers) and scaling factors (which should be rational) in all scaling arguments. This is explained in Corollary~\ref{cor:period}.

Finally, the geometric part of the construction, namely the proof of Theorem~\ref{t:packing}, consists in three main steps. First, we prove that balls centered at the vertices of a hexagonal lattice control geometrically the whole hexagons inside, if the radius of the balls is chosen appropriately. 
Second, given a domain $\Omega \subset \R^2$ with {\em non-trapping} boundary, we prove that we can fill $\Omega$ with a sufficiently small rescaling of such a hexagonal lattice, so that the union of the balls verifies GCC and do not touch the boundary $\d\Omega$. Finally, using a version of Vitali's lemma, we can add finitely many disjoint balls to obtain a union of balls with almost full measure.

\medskip 
The organisation of the article is as follows. Section~\ref{sec_construction} is devoted to the proof of Theorems~\ref{t:main-thm-schrod} and~\ref{t:main-thm-wave}, patching a solution from $0$ in $\bff_1$ to $1$ outside $\bff_{R_M}$. We first recall in Section~\ref{subsection_def_oscillation_etc}
the results needed from the companion paper~\cite{FLL:26}, and then complete the proof of Theorems~\ref{t:main-thm-schrod} and~\ref{t:main-thm-wave} in Section~\ref{section_end_of_proof}. In Section~\ref{s:mainresults}, we deduce a proof of Theorems~\ref{t:main-thm-schrodBalls} and~\ref{t:main-thm-waveBalls} by gluing different solutions. Section~\ref{s:geometric} is concerned with the geometric part of the paper, namely the proof of Theorem~\ref{t:packing}. Section~\ref{s:deflattice} deals with geometric properties of the hexagonal lattice, whereas Section~\ref{s:end-of-packing} concludes the proof of Theorem~\ref{t:packing}. 
We conclude the article with Appendix~\ref{appendix_non_trapping}, where we prove Proposition~\ref{prop_non_trapping}. The latter provides a simple characterization of domains of the plane having a non-trapping boundary, hence complementing the geometric part of the article.
\section{Gluing a solution to a constant function}
\label{sec_construction}
We prove in this section that the solutions we constructed in~\cite{FLL:26} can be glued to a constant. This is the content of the following two theorems.

\begin{theorem}[Junction from $0$ to $1$ for the Schrödinger equation]
		\label{t:main-thm-schrod}
		For any $\rho_0>1$ and $\eps >0$ there exist functions 
		$$
		\pot  \in  \bigcap_{\ell \in \N} \mathcal{G}^{2+\eps}(\R_{t};C^\ell_b(\R^2;\C)) , \quad \mathsf{u} \in  \bigcap_{\ell \in \N} \mathcal{G}^{2+\eps}(\R_{t};C^\ell_b(\R^2;\C)) 
		$$
		such that 
		\begin{equation}
			(-i \d_t - \Delta + \pot)\mathsf{u} = 0, \text{ in } \R \times\R^2,
		\end{equation}
		satisfying in addition 
		\begin{equation*}
			\begin{array}{l}
				\supp(\mathsf{u} ) = \R \times (\R^2\setminus B_1),  \quad \supp(\pot) \subset \R \times \{x \in \R^{2}, 1\leq |x| \leq \rho_0 \} ,  \\
				\mathsf{u}(t,x)=1, \quad \text{ for all }  t\in \R, \quad |x|\geq \rho_0 ,\\
				\|\mathsf{u} (t,\cdot)\|_{L^2(\bfr)} =\|\mathsf{u} (0,\cdot)\|_{L^2(\bfr)}  , \quad \text{ for all }t \in \R , \quad R>0,\\
                 \mathsf{u}(t+2\pi,x)=\mathsf{u}(t,x), \quad \text{ for all }  (t,x)\in \R\times \R^2.
			\end{array}
		\end{equation*}
	\end{theorem}
    \begin{remark}\label{rk:sizetorus}Note that in the case of the disk, we were able in \cite{FLL:26} to construct a similar counterexample without having $\mathsf{u}(t,x)=1$ for $|x|\geq \rho_0$, but satisfying $\|\pot\|_{C^{\ell_0}(\R_{t}\times\Int(\ID);\C)} \leq \eta $ for any given $\eta>0$. For similar reasons as the one described in Remark~\ref{rk:size}, this cannot be achieved here since,  because by restricting the solution of Theorem~\ref{t:main-thm-schrod} for $1<\rho_0<2$ to the square $\Omega=(-2,2)^{2}$ (resp. taking quotient to $\Omega =\R^2/R\Z^2$ for $R>2$), we obtain a solution of
	\begin{equation}
		\label{e:schrod-potsquare}
		\left\{
		\begin{array}{ll}
			(-i \d_t - \Delta + \pot)\mathsf{u} = 0 , & \text{ in } \R \times\Omega , \\
			\partial_{\nu}\mathsf{u}  =0 , & \text{ on } \R \times \d \Omega  , 
		\end{array}
		\right.
	\end{equation}
	  satisfying $\supp(\mathsf{u} ) = \R \times (\Omega\setminus B_1)$. This cannot hold for small $\pot$ since the Schr\"odinger equation \eqref{e:schrod-potsquare} with $\pot=0$ is observable from $B_1$, so the perturbation argument in~\cite[Proposition D.1]{FLL:26} proves unique continuation for small $\pot$ in $L^\infty_{t,x}$.
    \end{remark}
	
	Next is the analogue of Theorem~\ref{t:main-thm-schrod} for the wave equation, in which the critical Gevrey regularity $2+\eps$ is replaced by $1+\eps$.
	\begin{theorem}[Junction from $0$ to $1$ for the wave equation]
		\label{t:main-thm-wave}
		For any $\rho_0>1$ and $\eps >0$ there exist functions 
		$$
		\pot^W  \in  \bigcap_{\ell \in \N} \mathcal{G}^{1+\eps}(\R_{t};C^\ell_b(\R^2;\C)) , \quad \mathsf{u}^W \in  \bigcap_{\ell \in \N} \mathcal{G}^{1+\eps}(\R_{t};C^\ell_b(\R^2;\C)) 
		$$
		such that 
		\begin{equation}
			( \d^2_t - \Delta + \pot^W)\mathsf{u}^W = 0, \text{ in } \R \times\R^2,
		\end{equation}
		satisfying in addition 
		\begin{equation*}
			\begin{array}{l}
				\supp(\mathsf{u}^W ) = \R \times (\R^2\setminus B_1),  \quad \supp(\pot^W) \subset \R\times \{x \in \R^{2}, 1\leq |x| \leq \rho_0 \} ,  \\
				\mathsf{u}^W(t,x)=1, \quad \text{ for all } \quad t\in \R, \quad |x|\geq \rho_0 , \\
				\|\mathsf{u}^W (t,\cdot)\|_{L^2(\bfr)} =\|\mathsf{u}^W (0,\cdot)\|_{L^2(\bfr)}  , \quad \text{ for all }t \in \R , \quad R>0,\\
                 \mathsf{u}^W(t+2\pi,x)=\mathsf{u}^W(t,x), \quad \text{ for all }  (t,x)\in \R\times \R^2.
			\end{array}
		\end{equation*}
	\end{theorem}
    
Theorem~\ref{t:main-thm-schrod} (resp.~\ref{t:main-thm-wave}) proves existence of a solution $\mathsf{u}$ to the Schr\"odinger (resp. wave) equation (with potential) satisfying $\mathsf{u}=0$ inside $\R\times\bff_1$ and $\mathsf{u}=1$ outside $\R\times\bff_{\rho_0}$. 
  As observed in Remark~\ref{r:pseudoconvexite} (see also  the discussion in \cite[Section~1.2.3.]{FLL:26} or \cite{LL:23notes} for further precisions), due to unique continuation theorems using strong pseudoconvexity, it is not possible to construct a solution $\mathsf{u}$ to the Schr\"odinger (resp. wave) equation (with potential) satisfying $\mathsf{u}=1$ inside $\R\times\bff_1$ and $\mathsf{u}=0$ outside $\R\times\bff_{\rho_0}$. 
   	\subsection{Toolbox from~\cite{FLL:26}}
	\label{subsection_def_oscillation_etc}

 We collect here all the necessary information that we will need from our companion paper~\cite{FLL:26}, to which we refer for more details and precise definitions about the objects involved.

 We use polar coordinates $(r, \theta) \in \R_+^*\times \S^1$, $\S^1=\R/2\pi\Z$, for the space variable in $\R^2\setminus\{0\}$. Following~\cite{FLL:26} (essentially following~\cite{Kumano:63,Takase:21} in this respect), the construction relies on two oscillation scales $(\lambda_m)_{m \in \N}, (k_m)_{m \in \N}$ satisfying the following assumption.
 	\begin{assumption}[Oscillation scale $\lambda_m$] 
		\label{a:lambdam}
		We assume that there is $p \in (0, \frac{1}{5})$ and $A\geq1$ such that for all $m \in \N^{*}$ the sequence $(\lambda_m)_{m \in \N}$ satisfies the following properties
		\begin{itemize}
			\item $\lambda_m \in \N$,
			\item $\lambda_m<\lambda_{m+1}$ for all $m\in \N^{*}$,
			\item $m^{\frac{2}{p}} \leq \lambda_m \leq Am^{\frac{2}{p}}$ for all $m\in \N^{*}$,
			\item $ \displaystyle \lim_{m \to \infty} \frac{\lambda_{m+1}}{\lambda_m}=1.$
		\end{itemize}
	\end{assumption}
  The sequence $(k_m)_{m \in \N}$ is then defined by 
   \begin{equation}
		\label{def_of_k}
		k_m := \lambda_m \left(1-\frac{1}{m}\right) \quad \text{ for } m\in \N^* .
	\end{equation}

In particular, $\lambda_m \sim k_m$ as $m \to \infty$ and $p$ in this assumption is related to
 $\eps >0 $ the parameter $\eps>0$ quantifying the Gevrey regularities $1+\eps$ and $2+\eps$ in the main theorems (see Theorem~\ref{t:toolbox} below). With these sequences, the building blocks of the construction are the functions
\begin{equation}
		\label{e:defum}
		u_m(t,r ,\theta) :=F_m(r)e^{i(\lambda_m \theta-k^2_m t)}, \quad \text{ resp. }\quad \uw_m(t,r ,\theta) :=F_m(r)e^{i(\lambda_m \theta+k_m t)} ,
\end{equation}
where $F_m(r)=J_{\lambda_m}(k_mr)$ is a rescaled Bessel function. This implies in particular that $u_m$ and $\uw_m$ are \textit{exact} solutions of the Schrödinger and wave equation respectively
\begin{equation}
    (-i \partial_t -\Delta)u_m=0, \quad \text{ and }\quad (\partial^2_t-\Delta)\uw_m=0.
\end{equation}
The function $u$, resp. $\uw$ (which later on in~\cite{Kumano:63,Takase:21,FLL:26} are proved to be  solution to the Schr\"odinger, resp. wave equation with potential, see Theorem~\ref{t:toolbox} below) are then defined by    
	\begin{align}\label{def_of_u}
		u(t,r,\theta)&  := \check{A}_{M}(r)\,u_M(t,r,\theta)+\sum_{m=M+1}^{\infty} B_m(r) u_m(t,r,\theta), \\
\label{def_of_uw}
		\uw(t,r,\theta) & := \check{A}_{M}(r) \uw_M(t,r,\theta)+\sum_{m=M+1}^{\infty} B_m(r) \uw_m(t,r,\theta),
\end{align}
with some well chosen radial functions $\check{A}_M$, $B_m$ and some $M \in \N$ chosen sufficiently large. The functions $\check{A}_M$, $B_m$ satisfy
\begin{equation}
\label{prop_supports}
    \check{A}_M=1, \textnormal{ for } r\geq 1+\frac{1}{M+1},\quad \supp \check{A}_M\subset (1,+\infty), \quad \supp B_m(r) \subset \left(1+\frac{1}{m+2},1+\frac{1}{m}\right),
\end{equation}
which in particular makes the sum defining $u$ locally finite. We refer to~\cite[Section 2.1]{FLL:26}
for precise definitions. The next theorem collects the important information that we need concerning $u$ and $\uw$.
\begin{theorem}[Toolbox from~\cite{FLL:26}]
\label{t:toolbox}
For any $\eps>0$ and $\rho_0 >1$, and any $(\lambda_m)_{m \in \N}$ satisfying Assumption~\ref{a:lambdam} with $p \in (0, \frac{1}{5})$ and $\frac{4}{2-3 p} \leq 2 +\eps$, there exist $M_0\in \N^*$ and for all $M\geq M_0$ functions $\check{A}_M \in C^\infty(\R)$, $B_m \in C^\infty_c(\R)$ satisfying~\eqref{prop_supports} such that the following holds. The function $u$ defined accordingly by~\eqref{def_of_u} satisfies $u~\in  \bigcap_{\ell \in \N} \mathcal{G}^{2+\eps}(\R_{t};C^\ell([0,R]\times \S^1;\C))$ for all $R>0$ and there is $V  \in  \bigcap_{\ell \in \N} \mathcal{G}^{2+\eps}(\R_{t};C_{b}^\ell(\R_+^*\times \S^1;\C))$ with
\begin{equation}
			(-i \d_t - \Delta + V) u = 0 , \text{ in } \R \times \R_+^*\times \S^1,
			\end{equation}
		satisfying in addition $\supp u = \R \times [1,+\infty)\times \S^1$ and $\supp(V)\subset \R \times \left[1, 1+\frac{1}{M+1}\right] \times \S^1$. Moreover, there is $R_M>1$ with $ 1+\frac{1}{M+1}< R_M<\rho_0$ satisfying 
        \begin{equation}\label{e:ordreRM}
      F_M(R_M)=0, \quad F_M(r) >0  \textnormal{ for } 1 < r< R_M.
        \end{equation}
The same  result holds for the wave operator with $2+\eps$ replaced by $1+\eps$. More precisely, under Assumption~\ref{a:lambdam} with $p \in (0, \frac{1}{5})$ satisfying $\frac{2}{2-3 p} \leq 1 +\eps$, and for the same choice of $\check{A}_M \in C^\infty(\R)$, $B_m \in C^\infty_c(\R)$ and $M \in \N$ in the definition of $\uw$ in~\eqref{def_of_uw}, we have $\uw~\in  \bigcap_{\ell \in \N} \mathcal{G}^{1+\eps}(\R_{t};C^\ell([0,R]\times \S^1;\C))$ for all $R>0$ and there is $V^W  \in  \bigcap_{\ell \in \N} \mathcal{G}^{1+\eps}(\R_{t};C_{b}^\ell(\R_+^*\times \S^1;\C))$ such that
\begin{equation}
			(\d^2_t - \Delta + V^W) u^W = 0 , \text{ in } \R \times \R_+^*\times \S^1,
			\end{equation}
with $\uw, V^W$ satisfying the same support properties as $u, V$.        
\end{theorem}

Theorem~\ref{t:toolbox} is proved in~\cite{FLL:26}. More precisely, $u$ is defined in ~\cite[(2.10)]{FLL:26} and its support property is proved in~\cite[Lemma 2.2]{FLL:26}, the support property of $V$ is a consequence of its definition in~\cite[(2.15)(2.16)]{FLL:26}, the regularity of $u$ (resp. $V$) is proved in~\cite[Proposition 3.1]{FLL:26} (resp.~\cite[Theorem 4.1]{FLL:26}) and the property of $R_M$ is proved in~\cite[Lemma 5.3]{FLL:26} noticing that $R_M$ is chosen there as the first zero of $F_M$ which is a rescaled Bessel function. Finally,~\cite[Section 6]{FLL:26} deals with the case of the wave equation, that is with the properties of $\uw$ and $V^W$.

\begin{corollary}\label{cor:constructu}For any $\eps>0$, there exists $e_{\eps}\in \N^*$, so that making the particular choice 
\begin{equation}
\label{e:choixlambdan}
  \lambda_m : =m^{e_{\eps}}, \quad \text{ for } m\in \N,  
\end{equation}
the conclusions of Theorem~\ref{t:toolbox} hold for any $\rho_0>1$, together with the additional property that the functions $u$ and $u^W$ are $2\pi$-periodic in the time variable $t$.
\end{corollary}
\bnp
We define $e_{\eps}:=1+ \Bigl\lceil\max\left(10,\frac{3(2+\eps)}{\eps},\frac{3(1+\eps)}{\eps}\right)\Bigl\rceil\in \N^*$. Defining $p_\eps:=\frac{2}{e_{\eps}}$, it satisfies $p_\eps\in (0,1/5)$, $\frac{4}{2-3 p_\eps} \leq 2 +\eps$ and $\frac{2}{2-3 p_\eps} \leq 1 +\eps$. Let us now check Assumption~\ref{a:lambdam} with the choice \eqref{e:choixlambdan}, that is $\lambda_m=m^{\frac{2}{p_\eps}}$, $\frac{\lambda_{m+1}}{\lambda_m}=\left(1+\frac{1}{m}\right)^{\frac{2}{p_\eps}}$ so the second and fourth points are satisfied. The third point is satisfied even with $A=1$. Then $\lambda_m\in \N$ since $e_{\eps} \in \N^*$. Finally, using \eqref{def_of_k}, we verify $k_m=m^{e_{\eps}}-m^{e_{\eps}-1}\in \N$ since $e_{\eps} \in \N^*$ and $e_{\eps}-1 \in \N^*$. In particular, all the functions $u_m$ and  $u_m^W$ defined in \eqref{e:defum} are $2\pi$-periodic in the time variable $t$. Getting back to \eqref{def_of_u} and \eqref{def_of_uw}, where the sums are normally convergent, gives the expected result.
\enp
 
\begin{remark}
Notice that for $r \geq 1+\frac{1}{M+1}$, the support properties in~\eqref{prop_supports} imply that $\check{A}_M (r)=1$ and $B_m(r)=0, m \geq M+1$. As a consequence, recalling~\eqref{def_of_u} we have that
\begin{align}
\label{e:usurrgrand}
    u(t,r,\theta)& =u_M(t,r,\theta) \quad \textnormal{ and } \quad |u(t,r, \theta)|= |F_M(r)|, \quad \text{ for all }\quad r\geq 1+\frac{1}{M+1}, \\
    u^W(t,r,\theta)& =u^W_M(t,r,\theta)\quad  \textnormal{ and } \quad |u^W(t,r, \theta)|= |F_M(r)| \quad \text{ for all }\quad r\geq 1+\frac{1}{M+1}.
\end{align}
\end{remark}


\textit{From now on we focus on the case of the Schrödinger equation and write $$P := -i\d_t - \Delta.
$$
All proofs concerning the wave equation follow in exactly the same way, using $\uw$ instead of $u$, $V^W$ instead of $V$ and Theorem~\ref{t:toolbox}.}

\medskip

Using Theorem~\ref{t:toolbox}, we now deduce a proof of Theorem~\ref{t:main-thm-schrod}. As an intermediate step, we find a smooth function $\tilde{u}$ going from $u_M$ on $r\in\left[ 1+\frac{1}{M+1} , R_M\right]$ to a (small) constant function on $r \in \left[\rho_0, +\infty\right)$, with $\rho_0 > R_M$, and such that the potential $\pot =-\frac{P \tilde {u}}{\tilde{u}}$ is smooth on the whole interval $r\in\left[ 1+\frac{1}{M+1} , +\infty\right)$. The difficulty stems from the fact that such a function will have zeros. We can however allow for zeros to occur, \textit{if $P \tilde{u}$ also vanishes there}.  
    
    The idea is to add to $u_M$ a small constant $\eta_M>0$. Constants solve $P\eta_M=0$, so $u_M+\eta_M$ is still an exact solution. Close to $r=1+\frac{1}{M+1}$, $u_M$ dominates the constant. Close to $R_M$, $u_M$ is small (it vanishes at $R_M$) and the constant dominates. All the zeros of $u_M+\eta_M$ live in between, where nothing is cut off, hence $P\tilde u=0$ there. We switch the constant on where $u_M$ dominates, and switch $u_M$ off where the constant dominates.
\subsection{Proof of Theorem~\ref{t:main-thm-schrod}}
\label{section_end_of_proof}
    
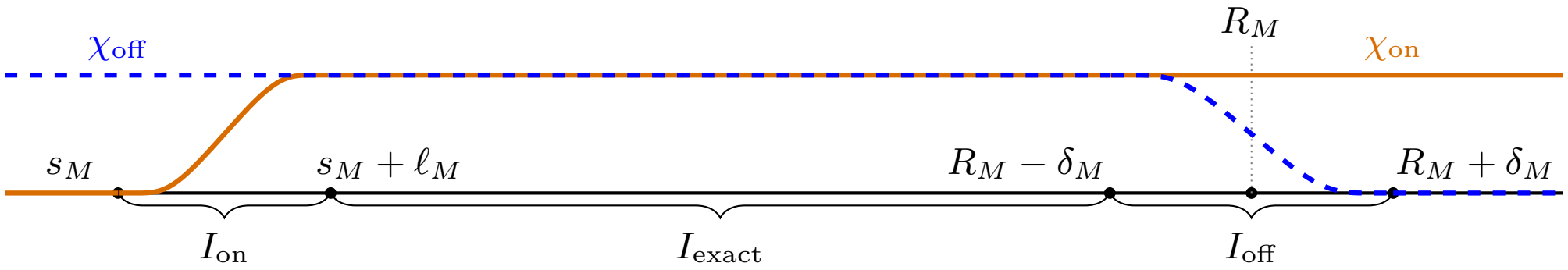
\begin{figure}[h]
		\centering
		\begin{tikzpicture}[x=12cm, y=1cm, font=\small]
			
			\def\eps{0.001}
			
			\coordinate (S0) at (0,0);     
			\coordinate (S1) at (0.15,0);  
			\coordinate (S2) at (0.70,0);  
			\coordinate (S3) at (0.80,0);  
			\coordinate (S4) at (0.90,0);  
			
			\draw[thick] (-0.08,0) -- (1.02,0);
			
			\foreach \p in {S0,S1,S2,S3,S4}
			\fill (\p) circle (1.4pt);
			
			\node[above, xshift=-4mm] at (S0) {$s_M$};
			\node[above, xshift=5mm]  at (S1) {$s_M+\ell_M$};
			\node[above, xshift=-7mm] at (S2) {$R_M-\delta_M$};
			\node[above, yshift=12mm] at (S3) {$R_M$};
			\draw[gray, densely dotted] (S3) -- (0.80,1.25);
			\node[above, xshift=7mm]  at (S4) {$R_M+\delta_M$};
			
			   \node[orange!85!black, above, yshift=10mm] at (S4) {$\chi_{\rm on}$};
			\node[blue, above, yshift=10mm] at (S0) {$\chi_{\rm off}$};
			
			\draw [decorate, decoration={brace, amplitude=6pt, mirror}] (S0) -- (S1) node[midway, below=6pt] {$I_{\rm on}$};
			\draw [decorate, decoration={brace, amplitude=6pt, mirror}] (S1) -- (S2) node[midway, below=6pt] {$I_{\rm exact}$};
			\draw [decorate, decoration={brace, amplitude=6pt, mirror}] (S2) -- (S4) node[midway, below=6pt] {$I_{ \rm off}$};
			
			\draw[very thick, orange!85!black] (-0.08,0) -- (0,0);
			\draw[very thick, orange!85!black, domain=\eps:0.15-\eps, samples=160, smooth, variable=\x]
			plot ({\x}, {
				exp(-1/(\x/0.15)) /
				( exp(-1/(\x/0.15)) + exp(-1/(1-(\x/0.15))) )
			});
			\draw[very thick, orange!85!black] (0.15,1) -- (1.02,1);
			
			\draw[very thick, blue, dashed] (-0.08,1) -- (0.70,1);
			\draw[very thick, blue, dashed, domain=0.70+\eps:0.90-\eps, samples=160, smooth, variable=\x]
			plot ({\x}, {
				exp(-1/((0.90-\x)/0.20)) /
				( exp(-1/((0.90-\x)/0.20)) + exp(-1/(1-((0.90-\x)/0.20))) )
			});
			\draw[very thick, blue, dashed] (0.90,0) -- (1.02,0);
			
		\end{tikzpicture}
		\caption{In orange the graph of $\chi_{\rm on}$, in dashed blue the graph of $\chi_{\rm off}$. The constant $\eta_M$ is switched on in $I_{\rm on}$, the function $u$ is switched off in $I_{ \rm off}$. Nothing is cut off in $I_{\rm exact}$, but there $P \tu =0$.}
		\label{transition_to_one}
	\end{figure}

	 To make the above precise, we fix $M$ as in Theorem~\ref{t:toolbox}, with the choice made in Corollary~\ref{cor:constructu}, and we recall that $1+\frac{1}{M+1}<R_M <\rho_0$. We choose some $s_M$ such that 
    \begin{equation}
    \label{e:possM}
      1+\frac{1}{M+1}< s_M < R_M .  
    \end{equation}
     We then let 
	\begin{align}\label{eq:choice_parameters}
		\ell_M:=\frac{R_M-s_M}{3}>0,\qquad \eta_M:=\frac12\min_{[s_M,\,s_M+\ell_M]} F_M>0.
	\end{align}
    Notice that $\eta_M$ is positive since $[s_M,s_M+\ell_M]\subset[s_M,R_M)$ is compact and $F_M>0$ there thanks to~\eqref{e:ordreRM}. Since $F_M(R_M)=0$, by continuity there is $\delta_M >0 $ such that
	\begin{align}\label{eq:choice_delta}
		|F_M(r)|\leq \frac{\eta_M}{2}\qquad \text{for } r\in[R_M-\delta_M,R_M+\delta_M].
	\end{align}
	We impose also $0<\delta_M< 2\ell_M=\frac{2}{3} (R_M-s_M)$ and $\delta_M<\rho_0-R_M$ so that (see as well Figure~\ref{transition_to_one})
	\begin{align}
		\label{e:ordretemps}
		s_M<s_M+\ell_M<R_M-\delta_M<R_M<R_M+\delta_M \leq \rho_0,
	\end{align}
	and we set
	\begin{align*}
		I_{\rm on}:=[s_M,s_M+\ell_M],\qquad I_{\textnormal{exact}}:=[s_M+\ell_M,R_M-\delta_M],\qquad I_{ \rm off}:=[R_M-\delta_M,R_M+\delta_M].
	\end{align*}
	
	Let $\chi_{\rm on},\chi_{\rm off}\in C^\infty(\mathbb{R},[0,1])$ satisfy
	\begin{align}
		& \chi_{\rm on}(r)=
		\begin{cases}
			0, & r\leq s_M,\\
			1, & r\geq s_M+\ell_M,
		\end{cases}
		\qquad
		\chi_{\rm off}(r)=
		\begin{cases}
			1, & r\leq R_M-\delta_M,\\
			0, & r\geq R_M+\delta_M , 
		\end{cases}\\ 
        & \supp (\chi_{\rm on}') \subset \Int(I_{\rm on}), \quad \text{ and } \quad \supp (\chi_{\rm off}') \subset \Int(I_{\rm off}) .
        \label{e:compact-suuupp}
	\end{align}
	The cut-off $\chi_{\rm on}$ switches the constant on in $I_{\rm on}$, and $\chi_{\rm off}$ switches $u$ off in $I_{ \rm off}$. 
	
	\bigskip 
	
 With the particular choice for $u$ made in Corollary~\ref{cor:constructu}, we now define the extension
	\begin{align}\label{def_of_tilde_u}
		\tilde u(t,r,\theta):=\chi_{\rm off}(r)\,u(t,r,\theta)+\chi_{\rm on}(r)\,\eta_M,
	\end{align}
which, up to a renormalization factor, will be the solution $\mathsf{u}$ in Theorem~\ref{t:main-thm-schrod}.
    
	The following lemma essentially follows from the definitions and is immediate looking at Figure~\ref{transition_to_one}.
	
	\begin{lemma}
		\label{lm:proputilde}
		The  function $\tu$ defined in polar coordinates by~\eqref{def_of_tilde_u} satisfies $\tu~\in  \bigcap_{\ell \in \N} \mathcal{G}^{2+\eps}(\R_{t};C^\ell_{b}(\R^2;\C))$ together with 
		\begin{enumerate}
			\item \label{i:utilde-1} $\tilde u=u$ for $r\leq s_M$, and $\tilde u=\eta_M$ for $r\geq R_M+\delta_M$;
			\item \label{i:utilde-2} $\tilde u=u_M+\eta_M\chi_{\rm on}$ and $|\tilde u|\geq \eta_M$ for $r \in I_{\rm on}$;
			\item \label{i:utilde-3} $\tilde u=u_M+\eta_M$ and $P\tilde u=0$ for $r \in I_{\textnormal{exact }}$;
			\item \label{i:utilde-4} $\tilde u=\chi_{\rm off} u_M+\eta_M$ and $|\tilde u|\geq \eta_M/2$ for $r \in I_{ \rm off}$.
		\end{enumerate} 
	\end{lemma}
	From the four points of the lemma, we see in particular that the zeroes of $\tilde u$ in $\{r\geq s_M\}$ lie in the interior of $I_{\rm exact}$. 
        
	\begin{proof}
            First, the regularity of $\tu$ is an immediate consequence of the definition of $\tu$ in~\eqref{def_of_tilde_u}, the regularity of $$ u~\in  \bigcap_{\ell \in \N} \mathcal{G}^{2+\eps}(\R_{t};C^\ell(\bfr;\C)),\quad \textnormal{ for all } R>0,$$  from Theorem~\ref{t:toolbox}, and of the fact that Gevrey spaces are stable under multiplication and summation. Note also that $\tilde u=\eta_M$ for $r\geq R_M+\delta_M$ so $\tu~\in \mathcal{G}^{2+\eps}(\R_{t};C^\ell(\bfr;\C))$ for all $R>0$ implies $\tu~\in   \mathcal{G}^{2+\eps}(\R_{t};C^\ell_{b}(\R^2;\C))$.
        
		We notice that thanks to \eqref{e:usurrgrand} and \eqref{e:possM}, $u=u_M$ for $r\geq s_M$ and therefore for $r\in I_{\rm on}\cup I_{\rm exact}\cup I_{\rm off}$. 
        Next, on $I_{\rm on}$ we have $\chi_{\rm off}=1$ and $u=u_M$, so $$|\tilde u| = |u_M+\eta_M\chi_{\rm on}|\geq |F_M|-\eta_M =F_M-\eta_M\geq 2\eta_M-\eta_M=\eta_M , $$ according to~\eqref{eq:choice_parameters}. On $I_{\rm exact}$ we have $\chi_{\rm off}=\chi_{\rm on}=1$, so $P\tilde u=Pu_M+P\eta_M=0$. On $I_{\rm off}$ we have $\chi_{\rm on}=1$, so $|\tilde u| = |\eta_M + \chi_{\rm off}u_M|\geq \eta_M-|F_M|\geq \eta_M/2$ according to~\eqref{eq:choice_delta}. 
        	\end{proof}

We next prove a lemma related to preserved quantities for the solution $\tu$.

	\begin{lemma}[Preservation of norms of $\tu$]
		\label{l:norme_de_u}
        Under Assumption~\ref{a:lambdam}, for all $M, R>0$, the function $\tu$ defined in~\eqref{def_of_tilde_u} satisfies, for all $\alpha,\beta,\gamma \in \N$ and $w = w(r) \in L^2_{\textnormal{loc}}((0,\infty), rdr)$, 
		\begin{equation}
			\|w \, \d_t^\alpha \d_r^\beta \d_\theta^\gamma \tu(t,\cdot)\|_{L^2(\bfr)}
			=
			\|w \, \d_t^\alpha \d_r^\beta \d_\theta^\gamma \tu(s,\cdot)\|_{L^2(\bfr)},
			\qquad \text{ for all } s,t\in\R,
		\end{equation}
		where we recall that $\bfr = \{x \in \R^2 , |x|\leq R\}$.
	\end{lemma}
	
	\begin{remark}
    		\label{r:other-norme_de_u}
		Note that the proof shows that not only norms are conserved, but also inner products of the form, for $w_1,w_2\in L^2_{\textnormal{loc}}((0,\infty), rdr)$,
		$$
		t \mapsto \Big( w_1 \, \d_t^{\alpha_1} \d_r^{\beta_1} \d_\theta^{\gamma_1} \tu(t,\cdot) , w_2 \, \d_t^{\alpha_2} \d_r^{\beta_2} \d_\theta^{\gamma_2} \tu(t,\cdot)\Big)_{L^2(\bfr)} .
		$$
	\end{remark}
	\begin{proof}
		We set $\tb_{M-1}(r) : = \eta_M\chi_{\rm on}(r)$, $\tb_M(r):=\chi_{\rm off}(r) \check{A}_M(r)F_M(r)$, and 
		$$
		\tb_m(r) := \chi_{\rm off}(r)B_m(r) F_m(r),\quad  \textnormal { for } m\geq M+1.
		$$ 
		Notice that the $\tb_m$'s are supported in $[1,+\infty)$ since $\chi_{\rm on}, B_m,\check{A}_M$ are, and they are real-valued functions since $\chi_{\rm on}, \chi_{\rm off}, B_m, \check{A}_M$ and $F_m$ are. Since the definition of $\tu$ only depends on $\lambda_m, k_m$ for $m\geq M$, we also set locally in this proof, with a slight abuse of notation, $\lambda_{M-1} :=0, k_{M-1}:=0$.
		Using the definitions of $u$ in~\eqref{def_of_u} and $\tu$ in~\eqref{def_of_tilde_u} together with~\eqref{e:defum}, we have with this notation
		\begin{align*}
		\tu(t,r,\theta)
         &= \chi_{\rm on}(r)\eta_M + \chi_{\rm off}(r) u(t,r,\theta) \\ 
        &= \chi_{\rm on}(r)\eta_M + \chi_{\rm off}(r)\left( 
\check{A}_{M}(r) u_M(t,r,\theta)+\sum_{m=M+1}^{\infty} B_m(r) u_m(t,r,\theta)
        \right) \\ 
			& = \sum_{m\geq M-1} \tb_m(r) e^{i\lambda_m\theta}e^{-ik_m^2t}.
		\end{align*}
		The sum is locally finite (see the proof of~\cite[Lemma 2.2]{FLL:26}) and converges in $C^\infty$ as a consequence of~\cite[Proposition 3.1]{FLL:26} (and its proof). We thus have 
		\begin{equation}
			\d_t^\alpha \d_r^\beta \d_\theta^\gamma \tu(t,r,\theta)
			= \sum_{m\geq M-1}  (-ik_m^2)^\alpha (i\lambda_m)^\gamma \tb_m^{(\beta)}(r) e^{i\lambda_m\theta}e^{-ik_m^2t}.
		\end{equation}
		From uniform convergence of the series, we may expand the squared norm, and integrate term by term, thus obtaining
		\begin{equation}
			\begin{aligned}
				& \|w \, \d_t^\alpha \d_r^\beta \d_\theta^\gamma  \tu(t,\cdot)\|_{L^2(\bfr)}^2 \\
				& =\int_0^R \int_0^{2\pi} \d_t^\alpha \d_r^\beta \d_\theta^\gamma \tu(t,r,\theta)\overline{\d_t^\alpha \d_r^\beta \d_\theta^\gamma \tu(t,r,\theta)} |w(r)|^2 r dr d\theta \\
				&=
				\sum_{m,j\geq M-1} k_m^{2\alpha} \lambda_m^\gamma k_j^{2\alpha} \lambda_j^\gamma
				e^{-i(k_m^2-k_j^2)t}
				\int_1^R \tb_m^{(\beta)}(r)\tb_j^{(\beta)}(r)|w(r)|^2 r dr 
				\int_0^{2\pi}e^{i(\lambda_m-\lambda_j)\theta}\,d\theta .
			\end{aligned}
		\end{equation}
		
        Since $\lambda_m \in \N$ and $\lambda_{M-1} = 0< \lambda_m < \lambda_{m+1}$ for all $m\geq M$ from Assumption~\ref{a:lambdam}, we deduce 
		$
			\int_0^{2\pi}e^{i(\lambda_m-\lambda_j)\theta}\,d\theta
			=2\pi\delta_{mj}.
		$
		Hence
		\begin{equation}
			\label{identity_norms_indep_of_t}
			\|w \, \d_t^\alpha \d_r^\beta \d_\theta^\gamma  \tu(t,\cdot)\|_{L^2(\bfr)}^2
			= 2\pi\sum_{m\geq M-1}  k_m^{4\alpha} \lambda_m^{2\gamma}
			\int_1^R |\tb_m^{(\beta)}(r)|^2|w(r)|^2 r dr , 
		\end{equation}
		which is indeed independent of $t$.
	\end{proof}

We can now complete the proof of Theorem~\ref{t:main-thm-schrod}.
\bnp[End of the proof of Theorem~\ref{t:main-thm-schrod}]
We first recall that, $\rho_0>1$ being fixed by the statement of Theorem~\ref{t:main-thm-schrod}, $R_M$ is given by Theorem~\ref{t:toolbox} and $\delta_M$ is chosen so that in particular $R_M+\delta_M \leq \rho_0$ in~\eqref{e:ordretemps}.
We now define the potential $\pot$, extending the potential $V$, by   
\begin{align}\label{eq:new_V}
		\pot(t,r,\theta) : =
		\begin{cases}
			V(t,r,\theta), &\text{for } r \leq s_M 
            ,\\ 
            0 , & \text{for } r \in I_{\rm exact} \text{ and } r \geq R_M+\delta_M , \\
			-\frac{P\tilde u}{\tilde u}(t,r,\theta), &\text{for } r \in I_{\rm on} \cup I_{\rm off} .
		\end{cases}
	\end{align}
where $V$ is the potential given by Theorem~\ref{t:toolbox} and $P=-i\d_t-\Delta$.

Recalling the definition of $\tilde u$ in~\eqref{def_of_tilde_u}, we have $\tilde{u}=\eta_M>0$ for $r\geq \rho_0 \geq R_M+\delta_M$. The statement of Theorem~\ref{t:main-thm-schrod} will follow after replacing $\tu$ by $\mathsf{u}:=\frac{\tu}{\eta_M}$, if we are able to prove all remaining properties for $\tu$ instead of $\mathsf{u}$. Namely, that $\pot$ and $\tu$ belong to the sought Gevrey class, that $\tu$ has the sought support property, and  that they solve the Schr\"odinger equation. Note that preservation of the $L^2$-norm of $\tu$ follows from Lemma~\ref{l:norme_de_u}.

        \medskip
We first prove that $\tu$ and $\pot$ belong to the sought Gevrey class.
Lemma~\ref{lm:proputilde} implies that $\tu \in \bigcap_{\ell \in \N} \mathcal{G}^{2+\eps}(\R_{t};C^\ell_{b}(\R^2;\C))$.
Concerning the regularity of $\pot$, we notice from Theorem~\ref{t:toolbox} that $\pot=V \in \bigcap_{\ell \in \N} \mathcal{G}^{2+\eps}(\R_{t};C^\ell(\left[1,s_M\right] \times \S^1;\C))$, with in addition $\supp(V)\subset \R \times \left[1,1+\frac{1}{M+1}\right] \times \S^1$, where we recall that $1+\frac{1}{M+1}<s_M$. 
For $r \in I_{\rm on} \cup I_{\rm off}$, recalling the definition of $\tu$ in~\eqref{def_of_tilde_u}, and that of the Laplace operator in polar coordinates $\Delta=\d^2_r+r^{-1}\d_r+r^{-2} \d^2_\theta$, we have 
\begin{align*}
P\tu & = P(\chi_{\rm off} u_M +\chi_{\rm on} \eta_M) = [P,\chi_{\rm off}] u_M +[P,\chi_{\rm on}] \eta_M \\
& = -\left(2\chi_{\rm off}'\d_r + \frac{\chi_{\rm off}'}{r} +\chi_{\rm off}'' \right) u_M
 -\left(\frac{\chi_{\rm on}'}{r} +\chi_{\rm on}'' \right) \eta_M .
 \end{align*}
 From Items~\eqref{i:utilde-2} and~\eqref{i:utilde-4} of Lemma~\ref{lm:proputilde}, we also have $|\tu|\geq \eta_M/2$ for $r \in I_{\rm on} \cup I_{\rm off}$. Since differentiation and division by a non vanishing function preserve the Gevrey regularity (see~\cite[Appendix~B]{FLL:26} in this precise setting), we obtain that 
$\pot =-\frac{P\tilde u}{\tilde u}\in \bigcap_{\ell \in \N} \mathcal{G}^{2+\eps}(\R_{t};C^\ell_{b}\big( (\Int(I_{\rm on}) \cup \Int(I_{\rm off}))\times \S^1;\C)\big)$, and~\eqref{e:compact-suuupp} in addition implies that 
\begin{equation}
    \label{e:supp_prop_for_q}
    \supp(\pot)\cap \big( \R_t\times (I_{\rm on} \cup I_{\rm off})\times \S^1 \big) \subset \R_t\times K \times \S^1,
\end{equation}
where $K = \supp(\chi_{\rm off}')\cup \supp(\chi_{\rm on}')$ is a fixed compact subset of $\Int(I_{\rm on})\cup \Int(I_{\rm off})$.

Finally, by definition of $\pot$ and the support property of $V$ in Theorem~\ref{t:toolbox}, we have $\pot = 0$ for $r \in I_{\rm exact}$, $r \geq R_M+\delta_M$, and $r\in \left[1+\frac{1}{M+1} ,s_M\right]$. Combined with the support property~\eqref{e:supp_prop_for_q} this shows that $\pot$ vanishes identically in a neighbourhood of each junction point $s_M$, $s_M+\ell_M$, $R_M\pm\delta_M$. Since $\pot$ moreover has the sought regularity in the interior of each of the intervals $(0,s_M]$, $I_{\rm on}$, $I_{\rm exact}$, $I_{\rm off}$ and $[R_M+\delta_M,+\infty)$, this concludes the proof that $\pot \in \bigcap_{\ell \in \N} \mathcal{G}^{2+\eps}(\R_{t};C^\ell_{b}( \R_+^*\times \S^1;\C))$.

\medskip
The support property of $\pot$ follows as well immediately from Lemma~\ref{lm:proputilde}.
Concerning the support of $\tu$, we know from Theorem~\ref{t:toolbox}  that $\supp(u)=\R_t\times [1,+\infty) \times \S^1$. Therefore, the definition of $\tu$ in~\eqref{def_of_tilde_u} implies 
$$
\supp(\tilde u)\cap (\R_t\times (0,s_M] \times \S^1) =\supp(u)\cap(\R_t\times (0,s_M] \times \S^1) =\R_t\times [1,s_M] \times \S^1 .
$$  
Lemma~\ref{lm:proputilde} implies that $\R_t\times (I_{ \rm on}\cup I_{ \rm off}) \times \S^1 \subset \supp(\tilde u)$. Finally, we see by the formula in Item~\eqref{i:utilde-3} of Lemma~\ref{lm:proputilde} together with the explicit expression of $u_M$ in~\eqref{e:defum} and the real-analyticity of the Bessel function $F_M$ that $\tilde u$ is real-analytic in $\R_t\times I_{ \rm exact} \times \S^1$ and non-identically vanishing. Therefore $\R_t\times I_{ \rm exact} \times \S^1 \subset \supp(\tilde u)$. In the remaining part $r\geq R_M+\delta_M$, we have $\tilde u=\eta_M$, so $\R_t\times [R_M+\delta_M,+\infty) \times \S^1\subset \supp(\tilde u)$, concluding the property $\supp(\tilde u)=\R_t\times [1,+\infty) \times \S^1$.

\medskip 
As for the equation solved by $\tu$, we see from the definition of $\pot$ that 
\begin{equation}
	(-i \d_t - \Delta + \pot) \tu = 0 ,  \quad \text{ in } \R \times\R^2.
	\end{equation}
Finally, the periodicity in time of $\tilde u$ follows from formula \eqref{def_of_tilde_u}, taking into account that the same property holds for $u$ with the choice done in Corollary~\ref{cor:constructu}.
\enp
The proof of Theorem~\ref{t:main-thm-wave} is exactly the same as in the Schr\"odinger case, using $u^W$ instead of $u$ in Theorem~\ref{t:toolbox}.

\begin{remark}
\label{rk:scaling}
By translation and scaling, for any ball $\bff^0= \bff(x_0,r_0)$, Theorem~\ref{t:main-thm-schrod} provides some functions $\mathsf{u}_0(t,x)=\mathsf{u}\left(\frac{t}{r_0^2},\frac{x-x_0}{r_0}\right)$, $\pot_0=\frac{1}{r_0^2}\pot\left(\frac{t}{r_0^2},\frac{x-x_0}{r_0}\right)$ solutions of
\begin{equation}
			\label{e:schrod-pot}
			(-i \d_t - \Delta + \pot_0)\mathsf{u}_0 = 0, \text{ in } \R \times\R^2,
		\end{equation}
        so that $\supp(\mathsf{u}_0)=\R\times (\R\setminus \Int(\bff^0))$ and $\mathsf{u}_0=1$ on $ \R\times (\R\setminus \Int(\bff(x_0,r_0\rho_0))) $. Now, $\mathsf{u}_0$ is $2\pi r_0^2$-periodic in time. For the wave equation, the scaling $\mathsf{u}_0^W(t,x)=\mathsf{u}^W\left(\frac{t}{r_0},\frac{x-x_0}{r_0}\right)$ gives similar results but the solution is $2\pi r_0$-periodic in time.
\end{remark}

\section{Proofs of Theorems~\ref{t:main-thm-schrodBalls} and~\ref{t:main-thm-waveBalls}}
\label{s:mainresults}
 We focus on the case of the Schrödinger equation and prove Theorem~\ref{t:main-thm-schrodBalls}. All proofs concerning the wave equation, in particular that of Theorem~\ref{t:main-thm-waveBalls}, follow in exactly the same way, using $\uw$ instead of $u$, $V^W$ instead of $V$ and Theorem~\ref{t:main-thm-wave}.

\begin{figure}[ht]
\centering
\begin{tikzpicture}[>=stealth]
\def\blob{plot[smooth cycle, tension=0.8] coordinates {(-4.3,0.2) (-3.5,2.1) (-0.9,2.9) (1.6,2.75) (4.0,2.8) (4.7,1.0) (4.3,-0.55) (3.9,-2.0) (1.2,-2.6) (-1.6,-2.8) (-3.9,-1.9)}}
\begin{scope}
\clip \blob;
\draw[line width=0.8cm, blue!18] \blob;
\end{scope}
\draw[thick] \blob;
\foreach \c/\r/\n in {{(-2.1,-0.1)}/0.75/1, {(0.2,0.74)}/0.5/2, {(2.55,-0.55)}/0.55/3}{
  \fill[green!20] \c circle ({\r+0.4});
  \draw[green!50!black] \c circle ({\r+0.4});
  \fill[orange!35] \c circle ({\r+0.2});
  \draw[dashed] \c circle ({\r+0.2});
  \fill[gray!45] \c circle (\r);
  \node at \c {$B_\n$};
}
\draw[<->] (-1.3955,0.1573) -- (-0.2697,0.5685);
\node at (-0.95,0.62) {$\delta$};
\draw[<->] (3.1,-0.55) -- node[above] {$\delta$} (4.3,-0.55);
\foreach \x in {3.5,3.9} \draw (\x,-0.62) -- (\x,-0.48);
\draw[<->] (-0.9,2.9) -- (-0.9,2.5) node[below] {$\delta/3$};
\draw[<->] (-2.1,-0.85) -- (-2.1,-1.25) node[below] {$\delta/3$};
\draw[line width=0.9pt] (0.554,1.094) -- (0.695,1.235);
\draw[very thin] (0.624,1.164) -- (1.2,1.45) node[right] {$\delta/6$};
\node (w) at (-3.0,1.35) {$W_1$};
\draw (w) -- (-2.70,0.50);
\node (p0) at (-0.75,-1.7) {$\psi=0$};
\draw (p0) -- (-1.36,-0.84);
\node[align=left] (p1) at (5.75,-1.6) {$\psi=1$\\ $\mathsf{\tu}=\phi_0$};
\draw (p1) -- (4.0,-1.2);
\node at (1.6,-1.6) {$u=1$};
\node at (3.0,1.9) {$\Omega$};
\node at (4.95,2.6) {$\d\Omega$};
\end{tikzpicture}
\caption{The balls $W_i$ (dashed) contain $\supp(\pot_i)$ and $\supp(u_i-1)$. The cut-off $\psi$ is $0$ on $\overline{U_i}$ (green), where $\mathsf{\tu}=u_i$, and $1$ at distance $\delta/3$ from $\d\Omega$ (blue), where $\mathsf{\tu}=\phi_0$.
}
\label{f:zones}
\end{figure}
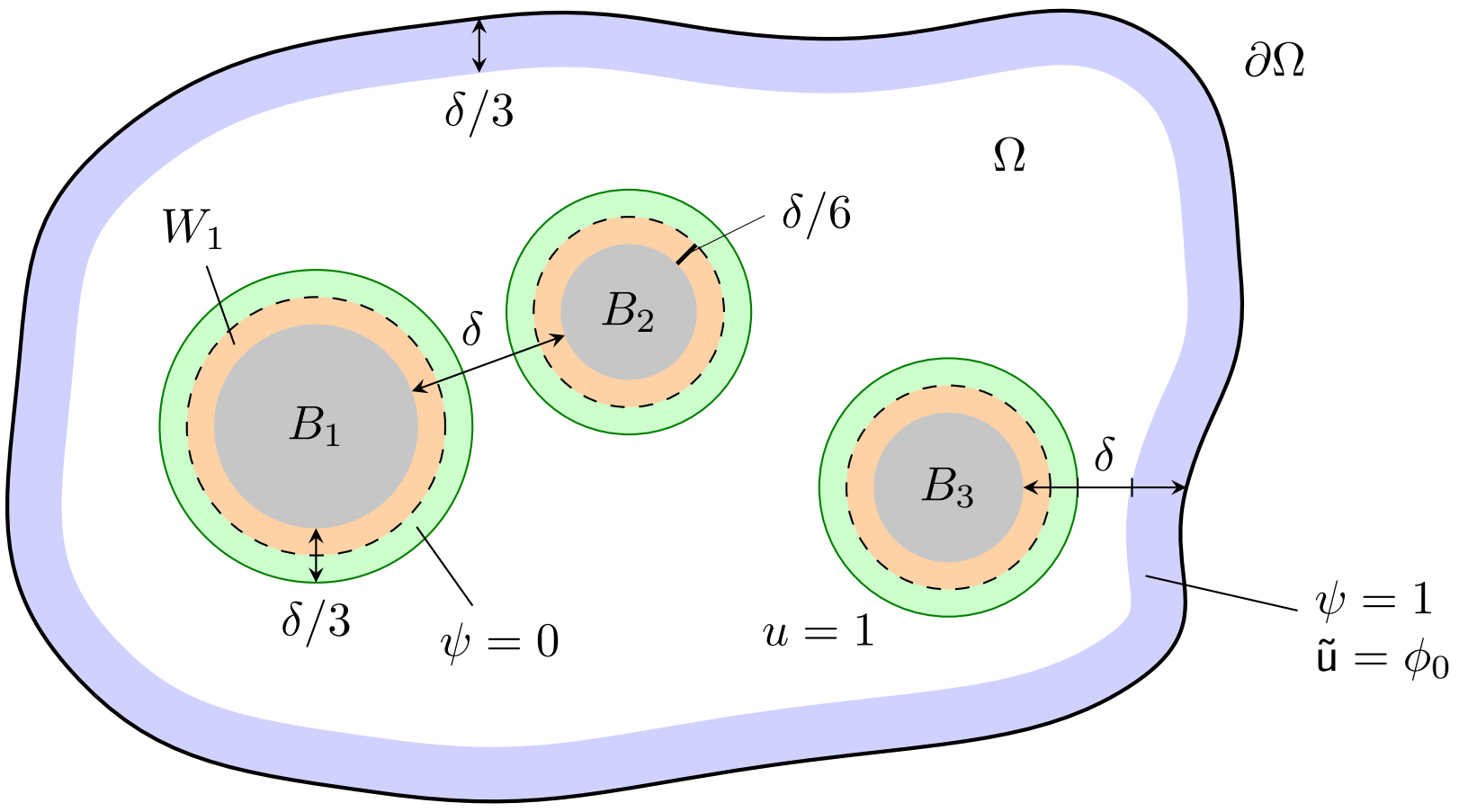

\bnp[Proof of Theorem~\ref{t:main-thm-schrodBalls}]
We treat first the case where $\Omega$ is a bounded domain of $\R^2$. By assumption, the closed balls $\bi$ are contained in the open set $\Omega \subset \R^2$. Hence there exists $\delta>0$ such that $\dist(\bi,\d \Omega)\geq \delta$ for all $i=1,\dots N$ and $\dist(\bi,\bj)\geq \delta$ for all $i\neq j$. Now we fix an index $i \in \{1,\dots,N\}$, write $\bi = \bff(x_i,r_i)$ with $x_i\in \Omega$ and $r_i>0$ and set
  $$ 
  W_i := \{x \in \R^2, \dist (x,\bi) \leq \delta/6 \}. $$
  Applying Theorem~\ref{t:main-thm-schrod} for $\rho_0=1+\frac{\delta}{6r_i}$, together with a translation and a rescaling of the functions (see Remark~\ref{rk:scaling} above with $x_0=x_i$ and $r_0 = r_i$), gives existence of  
  $$
\pot_i  \in  \bigcap_{\ell \in \N} \mathcal{G}^{2+\eps}(\R_{t};C^\ell(\R^2;\C)) , \quad \mathsf{u}_i \in  \bigcap_{\ell \in \N} \mathcal{G}^{2+\eps}(\R_{t};C^\ell(\R^2;\C)), 
$$
such that
\begin{equation}
	(-i \d_t - \Delta + \pot_i)\mathsf{u}_i = 0, \quad \text{ in } \R \times\R^2,
		\end{equation}
		satisfying in addition,  
		\begin{equation*}
			\begin{array}{l}
				\supp(\mathsf{u}_i) = \R \times \big(\R^2\setminus(\Int(\bi))\big), \quad \mathsf{u}_i=1, \text { on } \R \times (\R^2 \backslash W_i), \\
                \supp(\pot_i) \subset \R \times (W_i \setminus(\Int(\bi)) , \\
				\|\mathsf{u}_i (t,\cdot)\|_{L^2(B(x_i,R))} =\|\mathsf{u}_i (0,\cdot)\|_{L^2(B(x_i,R))}  , \quad \text{ for all }t \in \R \text{ and }R>0.
			\end{array}
		\end{equation*}
Recall that $\bff(x_i,R)$ denotes the closed ball of radius $R>0$ having the same center $x_i$ as the closed ball $\bi$. 
From the collection of all $\mathsf{u}_i,\pot_i$'s, we now define $u$ and $\widetilde{\pot}$ by
\begin{equation}
\label{e:defuOmega}
 u:=1+\sum_{i=1}^N (\mathsf{u}_i-1)\in  \bigcap_{\ell \in \N} \mathcal{G}^{2+\eps}(\R_{t};C^\ell_{b}(\R^2;\C)), \qquad \widetilde{\pot}:=\sum_{i=1}^N \pot_i \in  \bigcap_{\ell \in \N} \mathcal{G}^{2+\eps}(\R_{t};C^\ell_{b}(\R^2;\C)).   
\end{equation}
Since $\mathsf{u}_i-1$ and $\pot_i$ are supported in $\R\times W_i$ (see Figure~\ref{f:zones}), and, by definition of $\delta$,  $$W_j\cap \{x\in \R^2, \dist(x,\bi)<5\delta/6\} = \emptyset ,\quad \text{ for all } j\neq i,$$ we have
\begin{equation}
\label{e:u=ui}
u=\mathsf{u}_i \text{ on } \R\times\{x\in \R^2,\dist(x,\bi)<5\delta/6\}, \qquad u=1 \text{ on } \R\times\Big(\R^2\setminus \bigcup_{i=1}^N W_i\Big).
\end{equation}
In particular $\pot_i u=\pot_i \mathsf{u}_i$, so that 
$$
(-i\d_t-\Delta)u=\sum_{i=1}^N(-i\d_t-\Delta)\mathsf{u}_i=-\sum_{i=1}^N\pot_i\mathsf{u}_i=-\left(\sum_{i=1}^N\pot_i\right)u=-\widetilde{\pot}u.
$$ 
We obtain a non zero solution $u$ of $(-i\d_t-\Delta+\widetilde{\pot})u=0$ in $\R\times\R^2$, such that 
$$\supp(u) = \R \times \left( \R^2 \setminus \bigcup_{i=1}^N\Int(\bi)\right),  \quad \text{ and } u(t,x)=1 \text{ if }\dist(x,\bi)\geq\delta/6 \text{ for all }i \in \{1,\dots,N\}.
$$
This construction in particular concludes the proof of Theorem~\ref{t:main-thm-schrodBalls} in the case of  the Neumann boundary condition. Indeed, by definition of $\delta$, $u=1$ on $\{x\in\Omega,\dist(x,\d\Omega)<5\delta/6\}$, 
so that $\nabla u=0$ on this set and, in particular, $\d_\nu u=0$ on $\R\times\d\Omega$. As for the conservation of the $L^2$ norm, defining $U_i=\left\{x\in\Omega , \dist(x,\bi )< \delta/3\right\}=B(x_i,r_i+\delta/3)$, we notice that
$$
\nor{u(t, \cdot)}{L^2(\Omega)}^2=\sum_{i=1}^N\nor{u(t,\cdot)}{L^2(U_i)}^2+\nor{u(t,\cdot)}{L^2(\Omega\setminus\cup_i U_i)}^2 =\sum_{i=1}^N\nor{\mathsf{u}_i(t,\cdot)}{L^2(U_i)}^2+\nor{u(t)}{L^2(\Omega\setminus\cup_i U_i)}^2 .
$$
As a consequence of the conservation of the norm in Theorem~\ref{t:main-thm-schrod}, $\nor{\mathsf{u}_i(t,\cdot)}{L^2(U_i)}^2$ does not depend on $t$. Since the sets $U_i$ are balls and $u=1$ on $\Omega\setminus\bigcup_i U_i$, $\nor{u(t)}{L^2(\Omega\setminus\cup_i U_i)}^2$ does not depend on $t$ either and finally $\nor{u(t, \cdot)}{L^2(\Omega)}^2$ is time independent. To obtain the solution stated in the theorem, in the case of Neumann boundary condition, it suffices then to take $\mathsf{u}=u/\nor{u(0,\cdot)}{L^2(\Omega)}$ and $\pot=\widetilde{\pot}$.

\medskip
For the Dirichlet boundary condition, 
we denote by $\lambda_0 = \min_{u \in H^1_0(\Omega)}\frac{\|\nabla u\|_{L^2(\Omega)}^2}{\|u\|_{L^2(\Omega)}^2}$ the first eigenvalue of the Dirichlet Laplacian on $\Omega$. Since $\Omega$ is bounded, we know that $\lambda_0>0$ (Poincar\'e inequality), that $\lambda_0$ is simple and that the associated eigenspace is spanned by a positive eigenfunction $\phi_0$, that is to say 
$$
-\Delta \phi_0= \lambda_0 \phi_0, \qquad \phi_0=0 \text{ on } \d \Omega , \qquad \phi_0 >0 \text{ in } \Omega , \qquad \|\phi_0\|_{L^2(\Omega)}=1,
$$
see for instance \cite[Section 6.5.1, Theorem 2]{Evans:98}. In particular $\phi_0\geq 0$ on $\overline{\Omega}$, and, by compactness, there exists $\eta>0$ so that 
	\begin{equation}
		\label{infphi0}
		\phi_0(x)\geq \eta> 0 \quad\textnormal{ if }\quad \dist(x,\d\Omega )\geq \delta/6.
	\end{equation}
	According to the definition of $\delta$ at the beginning of the proof, there exist $\psi\in C^{\infty}(\overline{\Omega},[0,1])$ such that $\psi(x)=1$ if $\dist(x,\d\Omega )\leq \delta/3$ and $\psi(x)=0$ if $\dist(x,\bi)\leq \delta/3$ for one $i=1, \dots N$.  We now define 
    \begin{equation}
    \label{e:defutilde}
         \mathsf{\tu}(t,x) :=\psi(x)\phi_0(x)+(1-\psi(x))u(t,x). 
    \end{equation}
   Notice that by elliptic regularity $\phi_0$ is smooth so that $\mathsf{\tu} $ has the same regularity as $u$, that is $\mathsf{\tu} \in  \bigcap_{\ell \in \N} \mathcal{G}^{2+\eps}(\R_{t};C^\ell(\overline{\Omega};\C))$.  
   We now need to define the potential $\pot$. To do so, we cover $\Omega$ by open sets as 
   \begin{align}
   \label{e:omega-covering}
   & \Omega=U_{\d}\cup U_{0}\cup\bigcup_{i=1}^N U_i, \quad \text{ with } \\
& U_{\d} : =\left\{x\in\Omega, \dist(x,\d\Omega )< \delta/3\right\},
\quad U_i:=\left\{x\in\Omega, \dist(x,\bi )< \delta/3\right\} ,  \quad \text{ and} \nonumber \\
& U_{0}:=\left\{x\in\Omega, \dist(x,\d\Omega )> \delta/6\textnormal{ and }\dist(x,B_j)> \delta/6\textnormal{ for all } j\in \{1, \dots, N\}\right\} . \nonumber
   \end{align}
	\begin{itemize}
		\item In $U_{\d}$, we have $\mathsf{\tu}= \phi_0$ and we define $\pot:=-\lambda_0$ so that 
        $$
        P \mathsf{\tu}+\pot \mathsf{\tu}=\lambda_0\phi_0-\lambda_0\phi_0=0.
        $$
    In particular, this implies that $\supp(\mathsf{\tu})\cap (\R\times U_{\d})=\R\times U_{\d}$ together with the sought $\mathcal{G}^{2+\eps}(\R_{t};C^\ell_b(U_{\d};\C))$ regularity for all $\ell\in\N$. 
        \item In $U_i$ for one (unique) $i=1, \dots N$ (recall that $U_i\cap U_i=\emptyset$ for $i\neq j$), we have $\psi=0$ and 
        $$
        \mathsf{\tu}=u=\mathsf{u}_i,
        $$  
 thanks to~\eqref{e:u=ui} and $\mathsf{u}_i$ is a solution of the Schrödinger equation with potential $\pot_i$. Here we define 
 $$
 \pot:=\pot_i \in \bigcap_{\ell \in \N} \mathcal{G}^{2+\eps}(\R_{t};C^\ell_b(U_{i};\C)).
 $$    
 In the region $U_i$, we have finally $\supp(\mathsf{\tu})\cap (\R\times U_{i})=\supp(\mathsf{u}_i)\cap (\R\times U_{i})=\R\times \left(U_i \setminus \Int(\bi)\right)$.
    \item In $U_{0}$, we have $u=1$ so that $ \mathsf{\tu}(t,x)=\psi(x)\phi_0(x)+(1-\psi(x))$. In particular, $ \mathsf{\tu}$ is real valued and independent of $t$. Using $\psi(x)\geq 0$ together with~\eqref{infphi0}, we obtain 
    $$ 
    \mathsf{\tu}(t,x)\geq \psi(x)\eta+(1-\psi(x))\geq \min(\eta,1)>0.
    $$ 
    In particular, this implies that $\supp(\mathsf{\tu})\cap (\R\times U_{0})=\R\times U_{0}$.
    In this region defining, 
    $$
    \pot :=\frac{\Delta \mathsf{\tu}}{\mathsf{\tu}} =-\frac{P \mathsf{\tu}}{ \mathsf{\tu}} , 
    $$ 
    the functions $\mathsf{\tu}, \pot$ solve $(P+\mathsf{q})\mathsf{\tu}=0$ as well as $\d_t \mathsf{\tu}=\d_t \pot=0$, so that both $\mathsf{\tu}$ and $\pot$ have 
    the sought $\mathcal{G}^{2+\eps}(\R_{t};C^\ell_b(U_{0};\C))$ regularity for all $\ell\in\N$. 
	\end{itemize}
Note that, recalling~\eqref{e:omega-covering}, we have already obtained
\begin{equation*}
 \supp(\mathsf{\tu})= \supp(\mathsf{\tu})\cap \left(\R\times \left(U_{\d}\cup U_{0}\cup\bigcup_{i=1}^N U_i \setminus \Int(\bi)\right)\right)=\R\times \left(\Omega \setminus \bigcup_{i=1}^N \Int(\bi)\right)=\R\times(\Omega \setminus \omega).  
\end{equation*}
From the covering property~\eqref{e:omega-covering} together with the expression in each open set $U_0,U_i,U_\d$, we deduce directly that $\pot , \mathsf{\tu}$ both belong to $\bigcap_{\ell \in \N} \mathcal{G}^{2+\eps}(\R_{t};C^\ell(\overline{\Omega};\C))$ and satisfy
$$
(-i\d_t-\Delta+\pot)\mathsf{\tu}=0, \textnormal{ in } \R \times \Omega, \quad \mathsf{\tu}=\phi_0=0 \textnormal{ on } \d \Omega.
$$
To check the conservation of the $L^2$ norm, we decompose $\Omega$ into similar disjoint zones $\Omega=U_{\d}\sqcup F_{0}\sqcup\sqcup_{i=1}^N U_i$ with  $F_{0}\subset U_0$ defined by 
$$
F_0=\left\{x\in\Omega , \dist(x,\d\Omega )\geq  \delta/3\textnormal{ and }\dist(x,\bi )\geq \delta/3\textnormal{ for all } i=1, \dots N\right\}.
$$ 
We have 	
\begin{align}
		\nor{u(t,\cdot)}{L^2(\Omega)}^2=\nor{u(t,\cdot)}{L^2(U_{\d})}^2+\nor{u(t,\cdot)}{L^2(F_0)}^2+\sum_{i=1}^N\nor{u(t,\cdot)}{L^2(U_i)}^2.
	\end{align}
	We notice that for $i=1,\dots, N$, the sets $U_i$ are balls and Theorem~\ref{t:main-thm-schrod} gives the conservation of the $L^2$ norm on each one of them. Moreover, $u$ is constant in time on $U_{\d}$ and $F_0$ since $F_0\subset U_0$. This finishes the proof of the theorem when $\Omega$ is a bounded domain, after replacing $\mathsf{\tu}$ by 
    \begin{equation}
    \label{e:defufin}
      \mathsf{u}:=\frac{\mathsf{\tu}}{\nor{\mathsf{\tu (0)}}{L^2(\Omega)}} .   
    \end{equation}
 The case of $\T^2_\Gamma$ is very similar to the Neumann case. Since the balls $\bi=\bff(x_i,r_i)$ are regular and disjoint, we can choose $\delta>0$ such that $\delta<\operatorname{Inj}(\T^2_\Gamma)-r_i$ for all $i=1,\dots N$ and $\dist(\bi,\bj)\geq \delta$ for all $i\neq j$. In particular, defining instead $ 
  W_i := \{x \in \T^2_\Gamma, \dist (x,\bi) \leq \delta/6 \}=\bff(x_i, r_i+\delta/6)$, we see that $W_i$ is included in $B(x_i, r_i+\delta)$ on which the exponential map from $x_i$ is a diffeomorphism (and even an isometry) from $B_{\R^2}(0, r_i+\delta)$\footnote{We will use some specific notations for the balls of $\R^2$ and the ones of $\T^2_\Gamma$ only in this part.} to $B_{\T^2_\Gamma}(x_i, r_i+\delta)$. This allows to define the equivalent of the function $\mathsf{u}_i$ on $B_{\T^2_\Gamma}(x_i, r_i+\delta)$ and extend it to $1$ in $\T^2_\Gamma\setminus B_{\T^2_\Gamma}(x_i, r_i+\delta)$. The rest of the proof follows similarly with $\R^2$ replaced by $\T^2_\Gamma$.
	\enp
 \begin{corollary}\label{cor:period}
 Under the assumptions of Theorem~\ref{t:main-thm-schrodBalls}, assume that all the balls $\bi$ have radius $r_i\in \Q$. Then, the solution of Theorem~\ref{t:main-thm-schrodBalls} is $T$-periodic in time for some suitable $T\in 2\pi\Z$. The same holds for Theorem~\ref{t:main-thm-waveBalls}.
 \end{corollary}
 \bnp
Thanks to Remark~\ref{rk:scaling}, we see that the solutions $\mathsf{u}_i$ used in the proof are $2\pi r_i^2$-periodic in time. Since $r_i\in \Q$, we can write $r_i=\frac{p_i}{q_i}$ with $p,q\in \N^*$. Each $\mathsf{u}_i$ is also $T$-periodic with $T=2\pi \prod_{j=1}^N p_j^2$ since $\mathsf{u}_i(t+T)=\mathsf{u}_i(t+2\pi k  r_i^2 )= \mathsf{u}_i(t) $ with $k=q_i^2\prod_{j\in \llbracket 1,N \rrbracket \setminus \{i\}}   p_j^2\in \Z$. This gives the $T$-periodicity of $u$ thanks to formula~\eqref{e:defuOmega}. Formulas~\eqref{e:defutilde} and \eqref{e:defufin} provide the $T$-periodicity of $\mathsf{u}$. We obtain the same result for the wave equation with $T=2\pi \prod_{j=1}^N p_j$. 
 \enp

	\section{Proof of Theorem~\ref{t:packing}}
    \label{s:geometric}
    This section is devoted to the proof of Theorem~\ref{t:packing}, essentially stating that a domain with non-trapping boundary can be filled by a union of disjoint balls satisfying GCC.
    There are various ways of doing that. The strategy presented here is first to fill it with balls centered at vertices of an hexagonal lattice, and then to add many balls in the remaining holes to obtain a set of almost full measure.
	\subsection{Basic definitions and properties of hexagonal lattices}	
    \label{s:deflattice}
We consider the hexagonal unit lattice $\Gamma_1 := 2\Z +2 e^{i\frac{\pi}{3}}\Z$ (with the identification $\R^{2} \cong \C$), and, for $\delta>0$ to be chosen small, the rescaled lattice $\Gamma_{\delta}=\delta \Gamma_1$. 
We write 
$$\omega_{k} : =2e^{i\frac{k\pi}{3}}, \quad \omega_{6} :=\omega_{0}, \quad \text{ for }\quad k \in \{0,\dots,5\}, $$
and, for $x\in \Gamma_{\delta}$, define $H_{\delta}(x)$ to be the closed convex hull of the six points $x+\delta \omega_{k}$ for $k \in \{0,\dots,5\}$: in particular, $H_{\delta}(x)$ is a closed hexagon centered at $x$. We define also for $C_V >0$
	\begin{equation}
		\label{e:defVdelta}
		V_{\delta}(x)=\bigcup_{y\in \Gamma_{\delta}\cap B(x,C_V \delta)}B(y,\delta).
	\end{equation}
	
    Note that for any $C_V >2$, we have $x+\delta \omega_k \in \Gamma_\delta \cap B(x,C_V\delta)$ for all $k\in \{0,\dots,5\}$, hence $V_\delta(x)$ contains at least $B(x,\delta)$ and $B(x+\delta \omega_k,\delta)$. In addition, for $C_V >2$,
	\begin{equation}
		\label{e:inclushex}
		H_{\delta}(x)\subset B(x,(C_V+1)\delta).
	\end{equation}
	The lattice $\Gamma_{\delta}$ satisfies
	\begin{enumerate}
		\item \label{latticepropdisjoint}for any $x$, $y\in \Gamma_{\delta}$, $x\neq y$, $\dist(x,y)\geq 2\delta$. In particular, this implies $B(x,\delta)\cap B(y,\delta)=B(x,\delta)\cap \bff(y,\delta)=\emptyset$.
		\item \label{latticepropproche} there exists $C_{\Gamma}>0$ independent of $\delta$ so that for any $y\in \R^{2}$, there exists $x\in \Gamma_{\delta}$ so that $y\in H_{\delta}(x)$ and $\dist(x,y)\leq C_{\Gamma}\delta$.
		\item \label{latticepropcontrol}The conclusion of Lemma~\ref{lm:localcontrolHex} holds.
	\end{enumerate}
    
    Note that since $\dist (y,\Gamma_\delta)\leq 2\frac{\sqrt{3}}{3}\delta$ (distance of the center of the equilateral triangle of side $2\delta$ to its vertices) for all $y \in \R^2$, one can take any $C_\Gamma \geq 2\frac{\sqrt{3}}{3}$.
	\begin{lemma}
		\label{lm:localcontrolHex}For any $C_V>2$ (in the definition \eqref{e:defVdelta} of $V_{\delta}(x)$), every line passing through a point of the hexagon $H_{\delta}(x)$ meets $V_{\delta}(x)$. In particular, if  $B(x,(C_V+1)\delta)\subset \Omega$, $V_{\delta}(x)$ controls the hexagon $H_{\delta}(x)$ in the sense that for any $y\in H_{\delta}(x)$ and any $\xi_0 \in \R^2 \setminus\{0\}$, the corresponding ray of geometric optics meets $V_{\delta}(x)$, namely $\{y+t\xi_0, t \in \R\} \cap V_{\delta}(x) \neq \emptyset$.
	\end{lemma}
    Note that here, we use the fact that the metric is Euclidean in $\Omega$, geometric optics is described by the flow:
    $$
    \Omega \times (\R^2 \setminus\{0\}) \ni (x,\xi) \mapsto (x+t\xi, \xi ) \in  \Omega \times (\R^2 \setminus\{0\}) ,
    $$
    for all $t\in \R$ such that $x+t\xi \in \Omega$.
	\bnp
	By translation, we can assume $x=0$ and we drop the index $x$ to lighten the notations. By scaling, we can also assume $\delta=1$ and we drop the index $\delta$. We set $H:=H_1(0)$, $S:=H\cap \Gamma_1 = \{0\}\cup \{\omega_{k}, k=0,\dots,5\}$. We define also $U:=\cup_{y\in S}B(y,1)$ the balls with center in these vertices and now prove that $U$ satisfies the sought property. Since $U \subset V_1(0)$ (since $C_V>2$) this proves the result for $V_1(0)$.
	
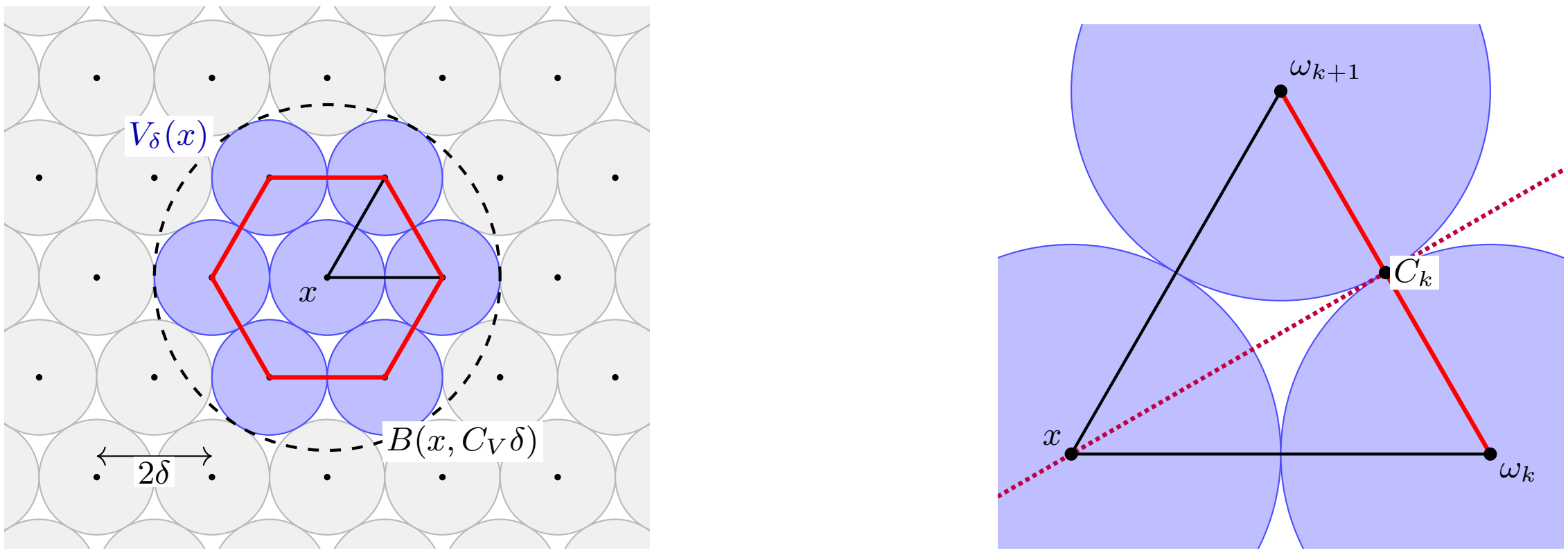
\begin{figure}[h]
	\centering
	\begin{tikzpicture}[scale=0.55, font=\small]
	\clip (-5.6,-4.7) rectangle (5.6,4.7);
	\foreach \m in {-5,...,5}{
		\foreach \n in {-3,...,3}{
			\pgfmathsetmacro\X{2*\m+\n}
			\pgfmathsetmacro\Y{sqrt(3)*\n}
			\filldraw[fill=gray!12, draw=gray!55] (\X,\Y) circle (1);
		}
	}
	\filldraw[fill=blue!25, draw=blue!70] (0,0) circle (1);
	\foreach \a in {0,60,...,300}
	\filldraw[fill=blue!25, draw=blue!70] (\a:2) circle (1);
	\foreach \m in {-5,...,5}{
		\foreach \n in {-3,...,3}{
			\pgfmathsetmacro\X{2*\m+\n}
			\pgfmathsetmacro\Y{sqrt(3)*\n}
			\fill (\X,\Y) circle (1.6pt);
		}
	}
	\draw[black, thick] (0,0) -- (2,0) -- (1,{sqrt(3)}) -- cycle;
	\draw[red, very thick] (0:2) -- (60:2) -- (120:2) -- (180:2) -- (240:2) -- (300:2) -- cycle;
	\draw[dashed, thick] (0,0) circle (3);
	\node[below left=-1pt] at (0,0) {$x$};
	\node[blue!70!black, fill=white, inner sep=1pt] at (-2.75,2.45) {$V_\delta(x)$};
	\node[fill=white, inner sep=1pt] at (2.35,-2.85) {$B(x,C_V\delta)$};
	\draw[<->] (-4,-3.1) -- (-2,-3.1) node[midway, below, fill=white, inner sep=1pt] {$2\delta$};
    \end{tikzpicture}
	\hfill
	\begin{tikzpicture}[scale=2, font=\small]
	\clip (-0.35,-0.45) rectangle (2.35,2.05);
	\filldraw[fill=blue!25, draw=blue!70] (0,0) circle (1);
	\filldraw[fill=blue!25, draw=blue!70] (2,0) circle (1);
	\filldraw[fill=blue!25, draw=blue!70] (1,{sqrt(3)}) circle (1);
	\draw[black, thick] (0,0) -- (2,0) -- (1,{sqrt(3)}) -- cycle;
	\draw[red, very thick] (2,0) -- (1,{sqrt(3)});
	\draw[very thick, purple, densely dotted] (210:0.6) -- (30:3.2);
	\foreach \P in {(0,0),(2,0),(1,{sqrt(3)}),(1.5,{sqrt(3)/2})} \fill \P circle (0.9pt);
	\node[above left=-1pt] at (0,0) {$x$};
	\node[below right=-1pt] at (2,0) {$\omega_k$};
	\node[above right=-1pt] at (1,{sqrt(3)}) {$\omega_{k+1}$};
	\node[right=1pt, fill=white, inner sep=1pt] at (1.5,{sqrt(3)/2}) {$C_k$};
	\end{tikzpicture}
	\caption{Left: the disks $B(y,\delta)$, the hexagon $H_\delta(x)$ (red, centred at $x$); dashed, the ball $B(x,C_V\delta)$ with $C_V=3$. Right: zoom on one triangle; the only line through $C_k$ missing $B(\omega_k,\delta)\cup B(\omega_{k+1},\delta)$ passes through $x$.}
	\label{f:hexagon-control}
\end{figure}

	We denote $h=\d H$ the boundary of the hexagon, that is the union of the segments between $\omega_{k}$ and $\omega_{k+1}$ (see the picture on the left in Figure~\ref{f:hexagon-control}).
	
	Let $\ell=\{x_{0}+t\xi_0,t\in\R\}$ be a line starting in $x_{0}\in H$ for a direction $\xi_0\neq 0$. Since $|x_{0}+t\xi_0|$ is continuous and converges to $+\infty$, we see that it intersects $h$ at a point $y\in h\cap \ell$.
	Since $\dist(\omega_{k},\omega_{k+1})=2$, we see that $h\cap U=h\setminus \{C_{k}, k=0,\dots,5\}$ where $C_{k}=\frac{\omega_{k}+\omega_{k+1}}{2}=e^{i\frac{k\pi}{3}}+e^{i\frac{(k+1)\pi}{3}}$ are the 6 centers of the segments of $h$. If $y\in U$, we get the expected result. Otherwise, $y=C_{k}$ for some $k$ and $\ell=\{C_{k}+t\xi_0,t\in\R\}$. Since the balls $B(\omega_{k},1)$ and $B(\omega_{k+1},1)$ are tangent at $y=C_{k}$ and the tangent between the circle is the line $\{tC_{k},t\in\R\}$, we observe (see the right hand side of Figure \ref{f:hexagon-control} for a representation of this situation) that the only  line $\ell$ passing through $y=C_{k}$, which intersects neither $B(\omega_{k},1)$ nor $B(\omega_{k+1},1)$ is $\ell=\{tC_{k},t\in\R\}$, $k\in\Z$. This line $\ell$ however passes through $0$, which belongs to $U$.
	
	For the second part of the statement, we notice that~\eqref{e:inclushex} reads $H_{\delta}(x)\subset B(x,(C_V+1)\delta)$ while the triangular inequality together with the definition \eqref{e:defVdelta} imply $V_{\delta}(x)\subset B(x,(C_V+1)\delta)$. So, by convexity, a segment between a point of $H_{\delta}(x)$ and a point of $V_{\delta}(x)$, given by the previous argument, should stay inside $B(x,(C_V+1)\delta)$. In particular, if $B(x,(C_V+1)\delta)\subset \Omega$, the segment between the two points does not touch $\d\Omega$ and is therefore part of a ray of geometric optics. 
	\enp

		\subsection{End of the proof of Theorem~\ref{t:packing}}
        \label{s:end-of-packing}
	We will rely on the following result, which uses the lattice $\Gamma_\delta$ defined in Section~\ref{s:deflattice} to cover $\Omega$ with disjoint open balls far from the boundary. 		
	\begin{lemma}
		\label{lm:boulebord}
       Let $\Omega$ be a bounded open set in $\R^2$ and set
        \begin{align}
        \label{e:def-W}
        W:=\bigcup_{x\in \Gamma_{\delta}; B(x,(C_V+1)\delta)\subset \Omega}H_{\delta}(x) \subset \R^2 .
        \end{align} Then, for any $\epsilon>0$, 
		there exists $\delta_0>0$ such that for all $\delta\in (0,\delta_0)$,
		\begin{align}
			\left\{y\in \Omega ,  \dist(y,\d\Omega)\geq \epsilon\right\}\subset W\subset \Omega.
		\end{align}
	\end{lemma}
	\bnp
	
	We observe first that $V_{\delta}(x)\subset B(x, (C_{V}+1)\delta)$ for any $x\in \Gamma_{\delta}$. 
	Let $y\in \Omega$ so that $\dist(y,\d\Omega)\geq \epsilon$ and therefore $B(y,\epsilon)\subset \Omega$. By property \eqref{latticepropproche} of the lattice, There exists $x\in \Gamma_{\delta}$ so that $y\in H_{\delta}(x)$ and $\dist(x,y)\leq C_{\Gamma}\delta$.
	
	Let $z\in B(x,\delta (C_{V}+1))$.  By triangle inequality, $\dist(z,y)\leq \dist(z,x)+\dist(x,y)< (1+C_{V}+C_{\Gamma})\delta$.  If $\delta< \frac{1}{1+C_{V}+C_{\Gamma}}\epsilon=:\delta_0$, this implies $\dist(z,y)<\epsilon$. So, we have proved $ B(x,\delta (C_{V}+1))\subset B(y,\epsilon)\subset \Omega$. In particular, since $y\in H_{\delta}(x)$, we have proved $y\in W$. This proves the first inclusion $\left\{y\in \Omega ,  \dist(y ,\d\Omega)\geq \epsilon\right\}\subset W$. The second one, that is $W\subset \Omega$, is an immediate consequence of~\eqref{e:inclushex} and of the definition of $W$.

	\enp
	
	We will also use the following result taken from \cite[Lemma A.3.]{LL:26}.
	\begin{lemma}\label{lemma:gcc-smaller-subset}
		Let $\Omega$ be a smooth bounded domain of $\R^d$ such that $\d \Omega$ has finite order contact with its tangents. Suppose that $(\omega, T)$, with $\omega$ open, satisfies GCC. Then there exist an open set $\widetilde{\omega}\Subset \omega$ and a time $0<\widetilde{T}<T$ such that $(\widetilde{\omega}, \widetilde{T})$ satisfies GCC.
	\end{lemma}
	Lemma~\ref{lemma:gcc-smaller-subset} is needed due to the fact that the balls obtained in Lemma~\ref{lm:boulebord} are not disjoint. It allows to obtain Theorem~\ref{t:packing}.

     The proof of Theorem~\ref{t:packing} proceeds in three steps. The first one, using the lattice described in Section~\ref{s:deflattice}, consists in finding a finite collection of open disjoint closed balls so that their union satisfies GCC. The closures of the balls provided by Lemma~\ref{lm:localcontrolHex} are not disjoint. The second step consists in reducing to smaller balls, the closure of which are disjoint, using Lemma~\ref{lemma:gcc-smaller-subset}.
    Finally, in the third step, using a variant of Vitali covering theorem, namely Theorem~\ref{cor:Vitali} below, we add disjoint balls to fill the remaining region up to a set of small measure.    
	\bnp[Proof of Theorem~\ref{t:packing}]
 
    We start with the case in which $\Omega$ is an open set of $\R^2$, with non-trapping boundary. The case of the torus $\T^2_\Gamma$ is treated afterwards. First, thanks to Lemma~\ref{lm:boulebord} and the assumption that the boundary is non-trapping, there exists $\delta>0$ so that the set $W$ defined in~\eqref{e:def-W}  
 
    satisfies GCC. Note that since $\Omega$ is bounded and the lattice is discrete, the set of $x\in \Gamma_{\delta}$ so that $B(x,(C_V+1)\delta)\subset \Omega$ is finite. Let $\gamma$ be a ray of geometric optics. In particular, $\gamma(t) = x_0 + t\xi_0$ for some $x_0 \in \Omega$ and $\xi_0\in \R^2\setminus\{0\}$, as long as $x_0 + t\xi_0\in \Omega$. Since $W$ satisfies GCC, there exists $x\in \Gamma_{\delta}$ so that $B(x,(C_V+1)\delta)\subset \Omega$ and $t_0 \in \R$ such that $\gamma(t_0)\in H_{\delta}(x)$. Using Lemma~\ref{lm:localcontrolHex} there is $t_1\in \R$ such that $\gamma(t_1) \in V_{\delta}(x)$ and hence the set 
    $$
    \omega_0:=\bigcup_{x\in \Gamma_{\delta}; B(x,(C_V+1)\delta)\subset \Omega}V_{\delta}(x),
    $$ 
    satisfies GCC. By definition, since $V_{\delta}(x)\subset B(x,(C_V+1)\delta)$, we have $ \omega_0\subset \Omega$. According to the last remark together with property~\eqref{latticepropdisjoint} of the lattice, $\omega_0$ is a finite union of disjoint open balls, which we rewrite as $ \omega_0=\bigcup_{i\in I}B(x_{i},\delta)$ for a finite set $I$ and where $x_{i}\in \Gamma_{\delta}\cap \Omega$. 
    
    For the second step, we use Lemma~\ref{lemma:gcc-smaller-subset} to find $\widetilde{\omega}\Subset  \omega_0$ satisfying GCC. Since $\overline{\widetilde{\omega}}\subset  \omega_0=\cup_{i\in I}B(x_{i},\delta)$, we have $\overline{\widetilde{\omega}}=\bigcup_{i\in I}B(x_{i},\delta)\cap \overline{\widetilde{\omega}}$ and in particular, for any $j\in I$, $\bff(x_{j},\delta)\cap\overline{\widetilde{\omega}}=\bigcup_{i\in I}\bff(x_{j},\delta)\cap B(x_{i},\delta)\cap \overline{\widetilde{\omega}}$. Using the point \eqref{latticepropdisjoint} of the properties of the lattice, we get $\bff(x_{j},\delta)\cap\overline{\widetilde{\omega}}=\bff(x_{j},\delta)\cap B(x_{j},\delta)\cap \overline{\widetilde{\omega}}=B(x_{j},\delta)\cap \overline{\widetilde{\omega}}$ for any $j\in I$. This yields therefore $
    \overline{\widetilde{\omega}}=\bigcup_{i\in I}B(x_{i},\delta)\cap \overline{\widetilde{\omega}}=\bigcup_{i\in I}\bff(x_{i},\delta)\cap \overline{\widetilde{\omega}}$. For each $i\in I$, $\bff(x_{i},\delta)\cap \overline{\widetilde{\omega}}$, is a compact set. So, $\delta_{i}=\max \{\dist(x_{i},y); y\in \bff(x_{i},\delta)\cap \overline{\widetilde{\omega}}\}$ is well defined and we have $\delta_{i}\in [0,\delta)$ since $\bff(x_{i},\delta)\cap\overline{\widetilde{\omega}}=B(x_{i},\delta)\cap \overline{\widetilde{\omega}}$. Since $I$ is finite, this allows to pick $\widetilde{\delta}>0$, $\widetilde{\delta}\in \Q$, with $\max_{i\in I}\delta_{i}<\widetilde{\delta}<\delta$. We have therefore found a finite set of points $x_i\in \Gamma_{\delta}$, $i\in I$ finite so that 
    $$
    \widetilde{\omega}\subset \bigcup_{i\in I}B(x_i,\widetilde{\delta})\subset \bigcup_{i\in I}\bff(x_i,\widetilde{\delta})\subset  \omega_0.
     $$
    Since $\widetilde{\delta}\in [0,\delta)$, the property \eqref{latticepropdisjoint} gives that the closed balls $\bff(x_i,\widetilde{\delta})$ are disjoint. Moreover, they do not touch the boundary since $\cup_{i\in I}\bff(x_i,\widetilde{\delta})\subset  \omega_0\subset \Omega$. Additionally, since $\widetilde{\omega}$ satisfies GCC, $\bigcup_{i\in I}B(x_i,\widetilde{\delta}) \supset \widetilde{\omega}$ also satisfies this property. This achieves the second step. 

For the third step, we add many balls. Note that adding balls preserves the GCC property. We apply Theorem~\ref{cor:Vitali} to $U=\Omega\setminus \cup_{i\in I}\bff(x_i,\widetilde{\delta})$ which is open. This provides a finite collection of disjoint closed balls $\bff(y_{k},\delta_{k})\subset \Omega\setminus \cup_{i\in I}\bff(x_i,\widetilde{\delta})$, $\delta_k\in \Q$, $k\in K$ such that
\begin{equation}
\label{e:meseta}
 \mes \left(\Omega \setminus \left(\cup_{i\in I}\bff(x_i,\widetilde{\delta}) \bigcup \cup_{k\in K}\bff(y_{k},\delta_{k})\right)\right) \leq \eta.   
\end{equation}
We have $\bff(x_i,\widetilde{\delta})$ and $\bff(y_{k},\delta_{k})\subset \Omega$ by construction. Moreover, since $\bff(y_{k},\delta_{k})\subset \Omega\setminus \cup_{i\in I}\bff(x_i,\widetilde{\delta})$, we have $ \bff(y_{k},\delta_{k})\cap \bff(x_i,\widetilde{\delta})=\emptyset$ for any $i\in I$, $k\in K$. Also, by construction in Theorem~\ref{cor:Vitali}, $\bff(y_{k_1},\delta_{k_1})\cap \bff(y_{k_2},\delta_{k_2})=\emptyset$ for $k_1$, $k_2\in K$, $k_1\neq k_2$. Similarly we already had $\bff(x_{i_1},\widetilde{\delta})\cap \bff(x_{i_2},\widetilde{\delta})=\emptyset$ for $i_1$, $i_2\in I$, $i_1\neq i_2$. Therefore, defining $J=I\cup K$, all the balls are disjoint and satisfy the expected property thanks to \eqref{e:meseta}. Notice that the union of the open balls also satisfies GCC since it was already the case for $\cup_{i\in I}B(x_i,\widetilde{\delta})$. This concludes the proof of the theorem when $\Omega$ is a bounded domain in $\R^2$. 

The case of $\T^2_\Gamma$ is similar. 
Fix $0<r<\operatorname{Inj}(\T^2_\Gamma)$, let $B :=B(0,r)+\Gamma$ be a regular ball in $\T^2_\Gamma$, and $S: =\d B(0,r)+\Gamma$ the associated sphere. Let $\Gamma=V_1\Z+V_2\Z$ with $(V_1,V_2)$ being a basis of $\R^2$ and $L_1:=\R V_1+\Gamma$ and $L_2:=\R V_2+\Gamma$ the associated lines. Define 
$$
A:=\left[(L_1\cup L_2)\setminus B \right]\cup S \subset \T^2_\Gamma.
$$ 
This is essentially the grid pattern in which we have replaced each intersection of lines by a small sphere. The set $A$ (seen as a subset of $\R^2$) does not contain any line, and as a consequence, the open set $\T^2_\Gamma\setminus A$ satisfies GCC in $\T^2_\Gamma$. Lemma~\ref{lemma:gcc-smaller-subset} (in a simpler compact boundaryless setting) applied to $\omega = \T^2_\Gamma\setminus A$ and a compactness argument imply that there exists $\epsilon >0$ so that $\left\{y\in \T^2_\Gamma , \dist(y,A)\geq \epsilon\right\}$ satisfies GCC in $\T^2_\Gamma$. Let $D:=(0,1)V_1+(0,1)V_2\subset \R^2$ (where $(0,1)\subset \R$ denotes the unit interval) be a fundamental domain of $\T^2_\Gamma$. Define 
$$
\Omega :=D\setminus \left[\bff(0,r)\cup \bff(V_1,r)\cup \bff(V_2,r)\cup \bff(V_1+V_2,r)\right] \subset \R^2,
$$ 
so that $\d \Omega=A \cap\overline{D}$. Applying Lemma~\ref{lm:boulebord} to this open set $\Omega$, and using what we have proved in the case of a domain $\Omega\subset \R^2$,  there exists a finite set of open balls $\omega_{\Omega}=\cup_{i\in I}B(x_i,\widetilde{\delta}) \subset \Omega$ having pairwise disjoint closures so that each ray starting at $\left\{y\in \Omega ,  \dist(y,\d\Omega)\geq \epsilon\right\}$ will meet $\omega_{\Omega}$ before touching $\d\Omega$. Now, we check that $\omega := \left[\omega_{\Omega}\cup B(0,r)\right]+\Gamma$ is a union of regular balls with pairwise disjoint closures, that satisfies GCC in $\T^2_\Gamma$. Indeed, given a geodesic curve $\R \ni t \mapsto \gamma(t) \in \T^2_\Gamma$, there exists $t_1\in \R$ so that $ \gamma(t_1)\in \left\{y\in \T^2_\Gamma ,  \dist(y,A)\geq \epsilon\right\}$, since this set satisfies GCC. We next notice that $\left\{y\in \T^2_\Gamma ,  \dist(y,A)\geq \epsilon\right\}\subset \T^2_\Gamma\setminus A \subset \left(B(0,r)\cup \Omega\right)+\Gamma$. Hence, either $\gamma(t_1)\in B(0,r)+\Gamma \subset \omega$, or otherwise, $\gamma(t_1)\in \Omega+\Gamma$. In the latter case, $\gamma(t_1)$ belongs in particular to $\left\{y\in \Omega ,  \dist(y,\d\Omega)\geq \epsilon\right\}+\Gamma$, and, by construction of $\omega_\Omega$, the curve $\gamma$ also meets $\omega_{\Omega} \subset \omega$ before touching $\d\Omega$. This concludes the proof in the case of the torus $\T^2_\Gamma$.
	\enp
In the course of the proof of Theorem~\ref{t:packing} we have used the following variant of the Vitali covering theorem.
\begin{theorem}[Vitali covering with finite number of balls]
\label{cor:Vitali}
 Let $U\subset \R^{d}$ be an open set with finite Lebesgue measure, and $\eta>0$. Then, there exists a finite family of disjoint closed balls $\bi=\bff(x_{i},\delta_{i})\subset U$, $\delta_i\in \Q$, $i\in I$ such that
$$\mes \biggl( U \setminus \bigcup_{i\in I}\bi \biggr) \leq \eta.$$
\end{theorem}
\begin{proof}
Theorem~\ref{cor:Vitali} follows immediately from~\cite[Theorem 1.26]{evans2015}. Indeed, \cite[Theorem 1.26]{evans2015} gives a countable family of closed balls $\bi$, with arbitrarily small diameter, such that 
$$
\mes \left (U \backslash \bigcup_{i=1}^\infty \bi \right)=0.
$$
The sets $A_m=U \backslash \cup_{i=1}^m \bi$ satisfy 
$$
A_1 \supset A_k \supset A_{k+1}... \textnormal{ and } \mes (A_1) <+\infty,
$$
hence
$$
\lim_{k \to \infty} \mes(A_k)= \mes \left(\bigcap_{k=1}^\infty A_k\right)= \mes \left (U \backslash \bigcup_{i=1}^\infty \bi \right)=0,
$$
and the statement of Theorem~\ref{cor:Vitali} follows by choosing $k$ large enough so that $\mes(A_k) \leq \eta/2$. The radius of the balls are not necessarily in $\Q$ at this step, but we can impose it by density of $\Q$, up to an arbitrary small loss of measure.
\end{proof}
    
	\begin{remark}
	Note that a direct elementary computation (reducing to the case $\delta=1$ and $x=0$) shows that for $\alpha>0$, the set $V_{\delta,\alpha}(x) = \bigcup_{y\in \Gamma_{\delta}\cap B(x,3\delta)}B(y,\alpha \delta)$ controls the hexagon $H_\delta(x)$ if and only if $\alpha +\alpha>\sqrt{3}$ (height of the triangle), i.e. $\alpha > \frac{\sqrt{3}}{2}\approx 0.87$. 
    In addition, the balls $\bff(y,\alpha \delta)$ for $y\in \Gamma_{\delta}$ are non-intersecting if and only if $\alpha < 1$. One can thus choose any $\alpha \in (\frac{\sqrt{3}}{2},1)$.
    This provides an alternative for the first two steps in the proof of Theorem~\ref{t:packing} which does not use  Lemma~\ref{lemma:gcc-smaller-subset}.
\end{remark}

\appendix
	\section{On the non-trapping boundary assumption}
    \label{appendix_non_trapping}

The goal of this appendix is to provide with a reformulation of the non-trapping boundary assumption of Definition~\ref{d:non-trapping-bdry}. We begin with a more precise definition of generalized geodesics and then state the characterization of the non-trapping boundary assumption in Proposition~\ref{prop_non_trapping}.

We follow the notations of \cite[Section 24.3]{Hoermander:V3} with $p(t,x,\xi_t,\xi_x)=-|\xi_t|^2+|\xi_x|^2$ the principal symbol of the wave operator $\d_t^2-\Delta$, defined on the symplectic manifold with boundary $S=T^*(\R \times \overline{\Omega})$. We denote by $\Sigma=p^{-1}(0)\subset S$ the characteristic set. The compressed characteristic set $\widetilde\Sigma$ is obtained from $\Sigma$
by identifying points lying on the same leaf of the foliation of $\partial S$
by the integral curves of $H_\phi$, where $\phi$ is a defining function of $\partial\Omega$. In the present setting, for $S$ a cotangent bundle and when $\phi$ only depends on $x$, it consists in identifying points $\rho\in T^*_{(t,x)}(\R \times \overline{\Omega})$, $x\in \d\Omega$, that have the same image by the projection to $T^*_{(t,x)} (\R \times \d \Omega)$, see ~\cite[Definition 24.2.2.]{Hoermander:V3}. The \emph{generalized bicharacteristic curves} are defined in~\cite[Definition 24.3.7.]{Hoermander:V3} and are paths $s\to \rho(s)\in \Sigma$ that may have jumps. Their projections to $\widetilde\Sigma$, called \emph{compressed generalized bicharacteristics}, are continuous when $\widetilde\Sigma$ is given the suitable topology. The Euclidean norm of $\rho_0\in \widetilde{\Sigma}$ is defined as $|\rho_0|^2=\xi_t^2+|\xi_x|^2$ if $j(t,x,\xi_t,\xi_x)=\rho_0$ where $j$ is the canonical application from $\Sigma$ to $\widetilde{\Sigma}$. We can check that it does not depend on the choice of the preimage of $\rho_0$. We write $\pi_x:\widetilde{\Sigma}\mapsto \overline{\Omega}$ for the projection on the $x$ variable, that is $\pi_x(\rho_0)=x$. It does not depend on the preimage either. Generalized geodesics are the projections of these curves to $\overline\Omega$,
normalized to have unit speed.
     \begin{definition}
    \label{d:defgeodes}
        A curve $s\mapsto \gamma(s)\in \overline{\Omega}$ is said to be a \emph{generalized geodesic} if there exists $\rho_0\in \widetilde{\Sigma}$ with $|\rho_0|=1/\sqrt{2}$ and a compressed generalized bicharacteristic $s\mapsto \rho(s)\in \widetilde{\Sigma}$ so that $\rho(0)=\rho_0$ and $\gamma(s)=\pi_x\rho(s)$.
    \end{definition}
    \begin{proposition}
\label{prop_non_trapping}
Assume that $\Omega\subset \R^2$ 
is a smooth bounded connected domain (i.e. $\d\Omega$ is a $C^\infty$ curve and, near each point of $\d\Omega$, $\Omega$ is on one side of $\d\Omega$), such that $\d\Omega$ has contact of finite order with its tangents. Then $\d\Omega$ is non-trapping in the sense of Definition~\ref{d:non-trapping-bdry} if and only if there exists $\mathsf{x}\in \Gamma_0$ so that $\kappa(\mathsf{x})<0$, where $\Gamma_0$ is the ``exterior connected component'' of $\d \Omega$ (see below for its definition) and $\kappa$ is the signed curvature.
\end{proposition}
We also refer to~\cite[Section 5.7, Proposition~1 and Remark~4]{DoCarmo-book} which, for a closed simple regular curve, gives the equivalence between having nonnegative curvature $\kappa(x)\geq 0$ and having convex interior set. In particular, $\d\Omega$ is trapping if the interior $U_0$ of the exterior boundary $\Gamma_0$ is convex, see below for the definitions. Note also that the first assumption states in particular that $\overline{\Omega}$ is a compact connected smooth manifold with boundary.

By compactness and the fact that $\Omega$ is a smooth domain, $\d \Omega$ has a finite number of connected components $\Gamma_0, \Gamma_1 , \dots , \Gamma_J$, which are all simple and closed manifolds of dimension $1$, so that $\d\Omega= \Gamma_0 \sqcup \Gamma_1 \sqcup \dots \sqcup \Gamma_J$. According to the Jordan curve theorem (see e.g.~\cite[Section 5.7, Theorem~1 p393]{DoCarmo-book}), 
for each $j \in \{0,\dots,J\}$, we have $\R^2\setminus \Gamma_j = U_j \sqcup V_j$ where $U_j,V_j$ are two disjoint connected open sets with $U_j$ bounded and $V_j$ unbounded, and $\d U_j = \Gamma_j = \d V_j$.

According to~\cite[Theorem 14.5, Chapter 5 p124] {newman1951elements} each connected component of $\R^2\setminus\Omega$ contains exactly one component of $\partial \Omega$, that is exactly one of the curves $\Gamma_j$. We denote by $\Gamma_0$ the one contained in the only unbounded component of $\R^2 \setminus \Omega$ and call it the~\textit{exterior boundary} of $\Omega$. Notice that this implies that
$\Omega \subset U_0$ and $ \Omega \subset  V_j $ for $j \geq1$.
\bnp[Proof of Proposition~\ref{prop_non_trapping}]
First, assume that there exists $\mathsf{x}\in \Gamma_0$, so that so that $\kappa(\mathsf{x})<0$. To begin, we will prove the following slightly weaker statement: 

\medskip
\emph{Claim:} Let $t\mapsto \gamma(t)\in \overline{\Omega}$ be a generalized geodesic. Then, there exists $t\in \R$ so that $\gamma(t)\in \Omega$.

\medskip
Assume that the claim is false. This implies that $\gamma(\R)\subset \d\Omega$. Since the $\Gamma_j$ are the connected components of $\d\Omega$ and $\gamma$ is a continuous curve, there exists $j_0\in \{0,\dots,J\}$ so that $\gamma(\R)\subset \Gamma_{j_0}$. The first part of Lemma~\ref{lm:difract} implies that $\gamma(\R) \subset \{x\in \Gamma_{j_0}; \kappa(x) \geq 0\}$, otherwise, $\gamma$ would exit the boundary. 
The second part of Lemma~\ref{lm:difract} implies that $\gamma$ has unit speed. In particular, $\gamma$ is a unitary path of $\Gamma_{j_0}$, seen as a connected compact Riemannian  manifold of dimension $1$ (without boundary). This implies that $\Gamma_{j_0}$ is diffeomorphic to $\S^1$, see~\cite[Th\'eor\`eme~55 p114]{Lafontaine:varietes} and we conclude that $\gamma(\R)= \Gamma_{j_0}$ (consider for instance the unique lifting of $\gamma$ to $\R$ which satisfies $|\dot{\gamma}(s)|\geq c_0>0$ for all $s\in \R$). Using either the  assumption if $j_0=0$ or Lemma~\ref{lm:curvint} below otherwise, we conclude that there exists $\mathsf{x}\in \Gamma_{j_0}$ so that $\kappa(\mathsf{x})<0$. This gives a contradiction to $\Gamma_{j_0}=\gamma(\R) \subset \{x\in \Gamma_{j_0}; \kappa(x)  \geq 0\}$ and proves the claim.

Finally, since the unit sphere bundle $S^*\overline{\Omega}$ (together with its compressed version) is compact, by a compactness argument similar to the proof of \cite[Lemma A.3.]{LL:26} (which we have stated here as Lemma~\ref{lemma:gcc-smaller-subset}), we obtain that $\Omega$ has non-trapping boundary.

Now, we prove the converse statement. We assume that $\kappa(x)\geq 0$ for any $x\in \Gamma_0$. Let $\mathsf{x}\in \Gamma_0$. Consider one glancing direction and the generalized bicharacteristic starting from this point. The second part of Lemma~\ref{lm:difract} implies that $\gamma$ has unit speed and remains in $\Gamma_0$ for a small time. A bootstrap argument implies that $\gamma(s)\in \Gamma_0$ for any $s\in \R$, which proves that $\d\Omega$ is trapping.
\enp

\begin{lemma}
\label{lm:curvint}
For any $j =1,\dots,J$, there exists $\mathsf{x}\in \Gamma_j$ so that $\kappa(\mathsf{x})<0$.
\end{lemma}
\bnp
Recall that $\kappa$ is the signed curvature of $\d\Omega$ with respect to the inward unit normal $n_\Omega$ to $\Omega$. The Gauss–Bonnet Formula~\cite[Theorem~9.3 p273]{Lee:book} (in the very simplified case of a smooth planar domain), applied to $U_j$ with boundary $\d U_j=\Gamma_j$, implies that the signed curvature $\kappa_j$ of the boundary $\Gamma_j$ satisfies $\int_{\Gamma_j} \kappa_j = +2\pi$ for $j =1,\dots , J$ (interior components). Here $\kappa_j$ is the signed curvature with respect to the inward unit normal $n_j$ to $U_j$. The inclusion $\Omega \subset V_j$ implies that $n_\Omega=-n_j$ and hence $\int_{\Gamma_j} \kappa = -2\pi$. So, for an interior boundary component $\Gamma_j$, $j =1,\dots,J$, there is at least a point where $\kappa <0$.
\enp
Note that, as a comparison, one has  $\int_{\Gamma_0} \kappa = 2\pi$ for the exterior component. 
\begin{lemma}
\label{lm:difract}
    Let $\mathsf{x}\in \d \Omega$ so that $\kappa(\mathsf{x})<0$, then each generalized geodesic passing through $\mathsf{x}$ exits the boundary. 

    Conversely, if there is a neighbourhood $O$ of $\mathsf{x}\in \d \Omega$ so that $\kappa(\mathsf{m})\geq 0$ for every $\mathsf{m}\in O$. Then, every generalized geodesic $\gamma$ with $\gamma(0)=\mathsf{x}$ starting in a glancing direction satisfies $\gamma(s)\in \d \Omega$ for $s\in (-\varepsilon,\varepsilon)$ with $\varepsilon>0$, and has unit speed. 
\end{lemma}
\bnp[Proof of Lemma~\ref{lm:difract}]
In local normal coordinates $(U,\Phi)$ where $U\ni \mathsf{x}$ is an open set of $\R^2$ and $\Phi$ a diffeomorphism from $U$ to $V:=\Phi(U)\subset \R^2$ (that we can assume of the form $(a,b)\times (c,d)$) with $\Phi(\mathsf{x})=(0,0)$, we write $\Omega\cap U$ as $\Phi(\Omega\cap U) =\{x_1>0\}\cap V$. The metric writes $g=dx_1^2+g_{22}(x_1,x_2)dx_2^2$ for some regular functions so that $g_{22}(x_1,x_2)> 0$ for $(x_1,x_2)\in V$. Up to another change of variable in the variable $x_2$, we can also impose $g_{22}(0,x_2)=1$ (normalizing the path $\gamma(s)=(0,s)$). In these coordinates, the inward pointing normal vector is $N(x_2)=(1,0)$ and the path $\gamma(s)=(0,s)$ has unit speed. The definition of the curvature in \cite[p273]{Lee:Riem-book} gives $\kappa(\gamma(s))=\left<D_s\dot{\gamma}(s),N(s)\right>=\left<D_{\frac{\partial}{\partial x_2}}\frac{\partial}{\partial x_2},\frac{\partial}{\partial x_1}\right>_{g(\gamma(s))}=\Gamma^1_{2,2}(\gamma(s))=\frac{1}{2}\sum_{l=1}^2 g^{1l}\left(\partial_2 g_{2l}+\partial_2 g_{l2}-\partial_lg_{22}\right)=-\frac{1}{2}(\partial_1g_{22})(0,s)$ where $\Gamma^i_{j,k}$ are the Christoffel symbols.  

From now on, we refer to \cite[Section 24.3]{Hoermander:V3} and use the notations therein. In the above coordinates, the principal symbol of the wave operator $p$ reads $p(t,x_1,x_2,\xi_t,\xi_1,\xi_2)=-\xi_t^2+\xi_1^2+h(x_1,x_2)\xi_2^2$ where $h(x_1,x_2)=g_{22}( x_1,x_2)^{-1}$. We can write $p(t,x_1,x_2,\xi_t,\xi_1,\xi_2)=\xi_1^2-r(x_1,y,\eta)$ with $(y,\eta)=(x_2,t,\xi_2,\xi_t)$ and $r(x_1,y,\eta)=-h(x_1,x_2)\xi_2^2+\xi_t^2$. We define $r_0(y,\eta):=r(0,y,\eta)=-\xi_2^2+\xi_t^2$ (recall $g_{22}(0,x_2)=1$ in the coordinates) and 
\begin{equation}
\label{e:r_1-kappa}
 r_1(y,\eta):=\d_{x_1} r(0,y,\eta)=-(\d_{x_1}h)(0,x_2)\xi_2^2=(\d_{x_1}g_{22})(0,x_2)\xi_2^2 = -2\kappa(0,x_2)\xi_2^2 .
\end{equation}
In these coordinates, the set of glancing points $G$ is $\Sigma\cap\{x_1=\xi_1=0\}$ with $\Sigma=p^{-1}(0)$, and can be identified as a subset of $T^* \d \Omega$ with coordinates $(y,\eta)=(x_2,t,\xi_2,\xi_t)$ and satisfying $r_0(y,\eta)= 0$ (so that  $(0,x_2,t,0,\xi_2,\xi_t)\in T^* \d \Omega\cap \Sigma$). In this notation, the set of strictly diffractive points is $G_{d}=\left\{(y,\eta); r_0(y,\eta)=0, r_1(y,\eta)>0\right\}$, 
 In particular, at the point  $\mathsf{x}$, that is $x_1=0$ and $y=0$ in our coordinates, $p(t,0,0,\xi_t,\xi_1,\xi_2)=0$ implies $\xi_1^2=r_0(0,\eta)$. 

Note that on $\{r_0(y,\eta)=0\}$,  $\xi_2= 0$ implies $\xi_t=0$ and therefore $\xi_1=0$ on $\Sigma$, that is $\xi=0$ which is the zero section. Hence~\eqref{e:r_1-kappa} implies that  \begin{equation}
\label{e:G_d=kappa}
G_d =\{(y,\eta), y=(x_2,t),r_0(y,\eta)=0,\kappa(0,x_2)<0\}.
\end{equation}

We consider first the case $\kappa(\mathsf{x})<0$. We have either $r_0(0,\eta)>0$, that is $(0,\eta)$ belongs to the set of hyperbolic points $\mathcal{H}=\left\{(y,\eta); r_0(y,\eta)>0\right\}$ 
or $r_0(0,\eta)=-\xi_2^2+\xi_t^2=0$ and in that case $r_1(0,\eta)=-2\kappa(0,0)\xi_2^2>0$, that is $(0,\eta)$ belongs to $G_d$.
As explained in \cite[p833]{BL:01}, if a generalized bicharacteristic curve $\rho(s)$ satisfies $\rho(0)=\rho_1\in \mathcal{H}\cup G_d$ ($G_d$ is denoted $\mathcal{G}^{2,+}$ in this reference), then, there exists $\varepsilon>0$ so that $x_1(\rho(s))>0$ for $0<|s|<\varepsilon$. This means that the ray $\rho$ exits the boundary, which proves the first statement of the lemma. 

We now consider the second case. Up to reducing the coordinate patch, we can assume $V$ has the form $(a,b)\times (-\varepsilon,\varepsilon)$ and $\kappa(0,x_2)\geq 0$ for $x_2\in (-\varepsilon,\varepsilon)$. Hence,~\eqref{e:G_d=kappa} implies that there is no diffractive point above $\{0\}\times(-\eps,\eps)$, that is $G=G\setminus G_d$. We compute the Hamiltonian and its gliding vector fields in these coordinates, see \cite[Definition~24.3.6]{Hoermander:V3} with $\phi(x,t)=x_1$:
    \begin{equation*}
        H_p=2\xi_1\frac{\d}{\d x_1}+2\xi_2h(x_1,x_2)\frac{\d}{\d x_2}-2\xi_t\frac{\d}{\d t}-\xi_2^2\left((\partial_{x_1}h)(x_1,x_2)\frac{\d}{\d \xi_1}+(\partial_{x_2}h)(x_1,x_2)\frac{\d}{\d \xi_2}\right),
    \end{equation*}
    so that $H_p^2\phi=2H_p \xi_1=-2(\partial_{x_1}h)(x_1,x_2)\xi_2^2$, $H_{\phi}=-\frac{\d}{\d \xi_1}$, $H_{\phi}^2p=\d_{\xi_1}^2p=2$ and 
     \begin{align*}
        H_p^{G}:=H_p+\frac{H_p^2\phi}{H_{\phi}^2p}H_{\phi}=H_p+(\partial_{x_1}h)(0,x_2)\xi_2^2\frac{\d}{\d \xi_1}.
    \end{align*}
 When restricted to the glancing set $x_1=0$, $\xi_1=0$, this gives, recalling $h(0,x_2)=g_{22}(0,x_2)^{-1}=1$,
   \begin{align*}
        (H_p^{G})_{|G}:=2\xi_2\frac{\d}{\d x_2}-2\xi_t\frac{\d}{\d t}.
    \end{align*}
    In particular, for any $\rho_0$ in the glancing set above $(t_0,\mathsf{x})$, we can write, in these coordinates, $\rho_0=(0,0,t_0,0,\xi_{2,0},\xi_{t,0})\in p^{-1}(0)$, that is, $\xi_{2,0}^2=\xi_{t,0}^2$. The trajectory $\rho(s)=(0,2\xi_{2,0}s,t_0- 2\xi_{t,0}s,0,\xi_{2,0},\xi_{t,0})$ satisfies $\rho(s)\in G\setminus G_d$ and $\frac{d }{d s}\rho(s)=H_p^{G}(\rho(s))$ for $s\in (-\varepsilon,\varepsilon)$. In particular, it is a generalized bicharacteristic arc of $p$ as in \cite[Definition~24.3.7]{Hoermander:V3} and it is the unique one since we have assumed that $\d \Omega$ has finite order contact with its tangents. So, if $\xi_{2,0}^2+\xi_{t,0}^2=1/2$, that is $\xi_{2,0}^2=\xi_{t,0}^2=1/4$, $\gamma(s)=\pi_x\rho(s)=(0,\sgn(\xi_{2,0})s)$ is a generalized geodesic that remains in the boundary and has unit speed. 
\enp

\medskip 

\noindent
\textbf{AI disclosure.} The authors only used an LLM as a reading tool in order to understand the scheme of the proof in~\cite{LLZ:26-1} (see Remark~\ref{remark_llm} for details) in the early stage of the project, as well as for help with the Tikz figures. All arguments, proofs, constructions and text of this article were obtained and written by the authors.
	\bibliographystyle{alpha}
	\bibliography{bibli}

\end{document}